\documentclass [11pt,oneside,a4paper,mathscr]{amsart}
\usepackage{graphicx} 
\usepackage{amssymb,amsmath,amsthm,amscd,cite,mathrsfs,graphicx,multicol,booktabs,arydshln,mathtools,stmaryrd,float}
\usepackage[cmtip,all,matrix,arrow,tips,curve]{xy}

\usepackage[margin=2.55cm]{geometry}
\usepackage{lipsum}
\usepackage{bm}
\usepackage{xypic}
\usepackage{tikz}
\usepackage{tikz-cd}
\usepackage[all]{xy}
\usepackage{caption}
\usepackage{easybmat}
\usepackage{enumerate}
\usepackage[hidelinks]{hyperref}
\usepackage{booktabs}
\usepackage{multirow}
\usepackage{array}

\newtheorem{thm}{Theorem}[section]

\newtheorem{lemma}[thm]{Lemma}
\newtheorem{prop}[thm]{Proposition}

\newtheorem{defn}[thm]{Definition}

\theoremstyle{plain}
\newtheorem{introtheorem}{Theorem}

\theoremstyle{definition}
\newtheorem{remark}[thm]{Remark}

\newcommand{\ZZ}{\mathbb{Z}}
\newcommand{\PP}{\mathbb{P}}

\newcommand{\CC}{\mathbb{C}}
\newcommand{\QQ}{\mathbb{Q}}

\newcommand{\OO}{\mathcal{O}}
\newcommand{\HH}{\mathbb{H}}

\newcommand{\Ban}{\operatorname{Ban}}
\newcommand{\vir}{\operatorname{vir}}
\newcommand{\op}{\operatorname{op}}
\newcommand{\F}{\mathsf{F}}
\newcommand{\GW}{\operatorname{GW}}
\newcommand{\KL}{\operatorname{KL}}

\newcommand{\Coef}{\operatorname{Coef}}
\newcommand{\weak}{\operatorname{weak}}
\newcommand{\ev}{\operatorname{ev}}
\newcommand{\pt}{\operatorname{pt}}
\newcommand{\opp}{\operatorname{op}}
\newcommand{\pr}{\operatorname{pr}}
\newcommand{\ord}{\operatorname{ord}}
\newcommand{\Res}{\operatorname{Res}}
\newcommand{\an}{\operatorname{an}}
\newcommand{\cl}{\operatorname{cl}}
\newcommand{\vdim}{\operatorname{vdim}}
\newcommand{\capp}{\operatorname{cap}}
\newcommand{\Deck}{\operatorname{Deck}}
\newcommand{\Pic}{\operatorname{Pic}}
\newcommand{\red}{\operatorname{red}}

\title{Gromov--Witten Theory of the Banana Manifold in Base Degree One}
\author{Stephen Pietromonaco}

\begin{document}

\begin{abstract}
    We study the Gromov--Witten theory of the banana Calabi--Yau threefold graded by degree over the base of the Abelian surface fibration $\pi : X_{\text{Ban}} \to \mathbb{P}^{1}$. In the case of genus zero and base degree one we get an explicit formula for the Gromov--Witten potential in terms of a multiplicative lift of the quasi-Jacobi form $\phi_{0,1} - E_{2}\phi_{-2,1}$ as well as a Siegel--Jacobi theta series for the $E_{8}$ lattice. The proof involves establishing a connection to the open Gromov--Witten invariants (with boundary on a Lagrangian torus) of a local toric model of a neighbourhood of a singular fiber in the threefold. Moreover, in every genus and base degree for which the Gromov--Witten potentials are defined, we prove that they satisfy the elliptic transformation law of a Siegel--Jacobi form for the $E_{8}$ lattice. 
\end{abstract}

\maketitle

\section{Introduction}

\subsection{The Banana Manifold}\label{subsec: Banana Manifold Intro}

Let $p : S \to \PP^{1}$ be a generic rational elliptic surface with a section and twelve nodal fibers. The \emph{banana manifold} \cite{BryanBanana,BryanPietromonacoNanoBanana,OberdieckBanana} is a smooth Calabi--Yau threefold defined as the small resolution
\[
X_{\Ban} = \text{Bl}_{\Delta}(S \times_{\PP^{1}} S)
\]
where we blow up along the diagonal Weil divisor $\Delta \subset S \times_{\PP^{1}} S$ containing the twelve singular points in the fiber product. We have the following commutative diagram
\[
\begin{tikzcd}
    & X_{\Ban} \arrow[rd, "\pi_{2}"] \arrow[ld, "\pi_{1}" '] \arrow[dd, "\pi"] & \\
    S  \arrow[rd, "p"'] & & S \arrow[ld, "p"]\\
    & \PP^{1}  &
\end{tikzcd}
\]
where $\pi_{1}, \pi_{2}$ denote the projections to the first and second factors, respectively. Each of these projections give $X_{\Ban}$ the structure of an elliptic fibration (with non-integral fibers) over $S$. Moreover, $\pi$ defines an Abelian surface fibration over $\PP^{1}$.

Let $[B_{0}], f \in H^{2}(S, \ZZ)$ be the class of the zero section and fiber of $p$, respectively. We define the following three rational divisor classes on the banana manifold
\[
W_{1} = \pi_{1}^{*}([B_{0}] + \tfrac{1}{2}f), \quad W_{2} = \pi_{2}^{*}([B_{0}] + \tfrac{1}{2}f), \quad W_{3} = [\Delta^{\text{op}}]-W_{1} - W_{2}
\]
where $[\Delta^{\text{op}}]$ is the class of the anti-diagonal. Let $F$ be the class of a smooth fiber of $\pi$. The banana manifold has Hodge number $h^{1,1} = 20$, and we can give the following description over $\QQ$ of the twenty divisor classes:
\[
H^{2}(X_{\Ban}, \QQ) = \text{Span}_{\QQ}(F, W_{1}, W_{2}, W_{3}) \oplus \pi_{1}^{*} \Lambda_{\QQ} \oplus \pi_{2}^{*} \Lambda_{\QQ}.
\]
In this identification, $\Lambda :=E_{8}(-1) \subset H^{2}(S, \ZZ)$ is the rank eight lattice of sections of the generic rational elliptic surface $S$, which we tensor by $\QQ$ and pull back to $X_{\Ban}$ along both $\pi_{1}$ and $\pi_{2}$. 

\begin{figure}[htbp]
    \centering
    \includegraphics[width=0.35 \textwidth]{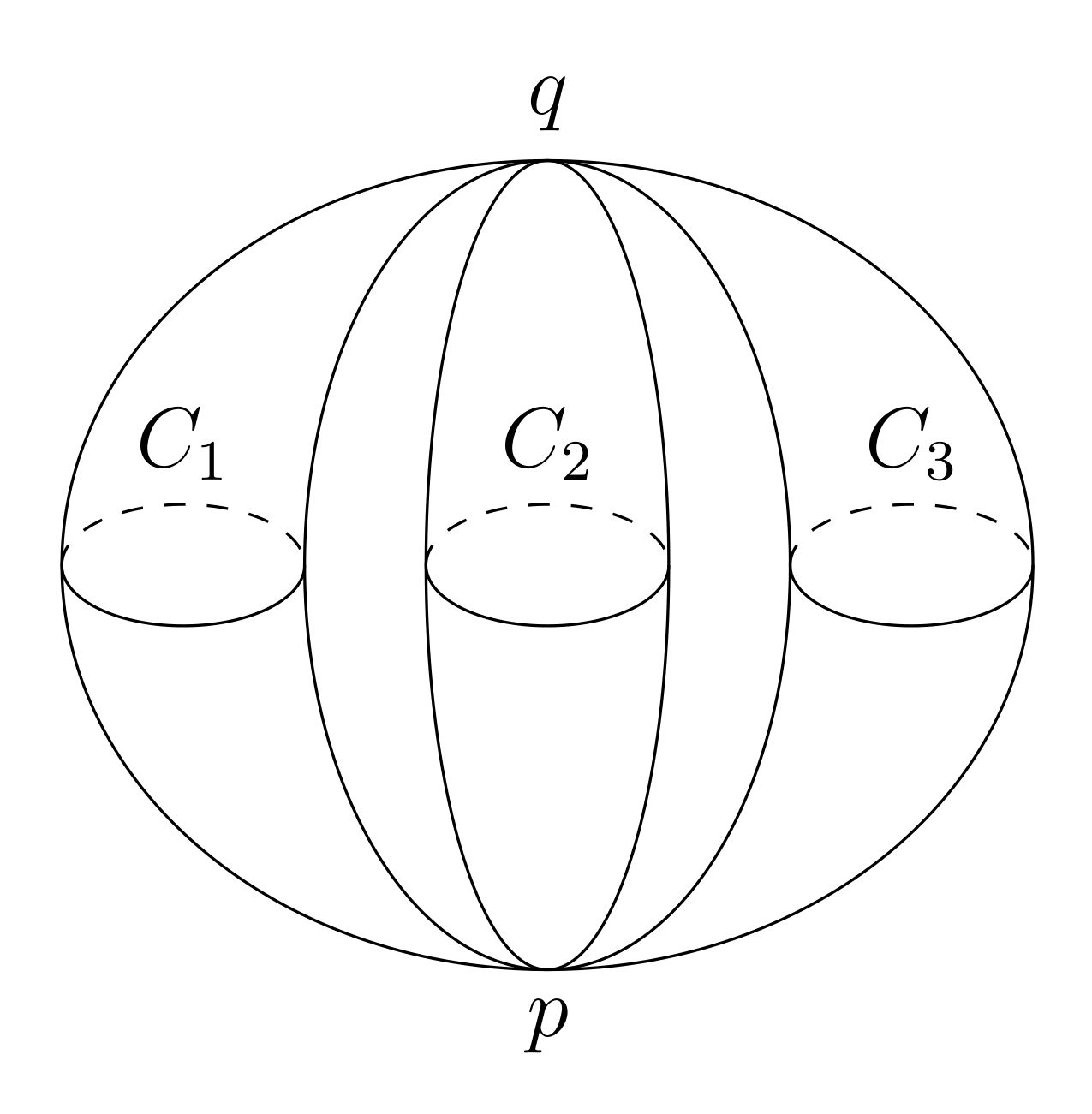}
    \caption{A \emph{banana configuration} of three rational curves $C_1,C_2,C_3$, meeting at the two points $p$ and $q$.}
    \label{fig:banana-curves}
\end{figure}

The smooth fibers of $\pi$ are all self-products of elliptic curves. There are twelve identical singular fibers, each of which is a non-normal toric surface whose toric boundary is a ``banana configuration" of three rational curves (see Figure \ref{fig:banana-curves}). The classes of $C_{1}, C_{2}, C_{3}$ generate the lattice of effective cycles supported in the fibers of $\pi$.

\subsection{Gromov--Witten Theory}\label{sec: GW sec in intro}

In this paper, we are primarily interested in the Gromov--Witten theory of the banana manifold. The Gromov--Witten invariants of a variety are virtual counts of parameterized maps from curves into the variety \cite{KontsevichManin1994,PandharipandeThomas2014}, and originated in physics in the realm of topological string theory. For a compact Calabi--Yau threefold $X$ these invariants are defined by 
\[
\GW_{g,\beta}(X) = \int_{[\overline{M}_{g}(X, \beta)]^{\vir}} 1 \in \QQ,
\]
where $[\overline{M}_{g}(X, \beta)]^{\vir}$ is the virtual fundamental class of the moduli space of stable maps of genus $g$ and class $\beta \in H_{2}(X, \ZZ)$. The above integral is equivalently the degree of this zero-dimensional cycle in the rational Chow group of $\overline{M}_{g}(X, \beta)$. 

After defining the Gromov--Witten invariants, one typically assembles them into a formal generating series. To this end, we describe the relevant variables in the case of the banana manifold. Let $\HH_{2}$ denote the Siegel upper-half space of degree two. We define coordinates on $\HH_{2}$ in the standard way together with a pair of elliptic variables valued in $\Lambda_{\CC} = \Lambda \otimes \CC$
\begin{equation}\label{eqn: Siegel upper half variables}
\Omega = \begin{pmatrix}
\tau & z \\
z & \rho
\end{pmatrix} \in \HH_{2} \qquad \quad (v_{1}, v_{2}) \in \Lambda_{\CC}^{2}.
\end{equation}
Then in terms of the coordinates on the Siegel upper-half plane, we introduce formal variables
\[
Q=e^{2 \pi i \rho}, \quad q=e^{2 \pi i \tau}, \quad y=e^{2 \pi i z}.
\]

It is convenient to assemble into a generating series the Gromov--Witten invariants of $X_{\Ban}$ for fixed degree $k$ over the base $\PP^{1}$ of the Abelian surface fibration:

\begin{defn}
For all pairs of non-negative integers $(g,k) \notin \{ (0,0), (1,0) \}$, we define the Gromov--Witten potential of genus $g$ and degree $k$ to be the formal series
\[
\F_{g,k}(\Omega ; v_{1}, v_{2}) = \sum_{\pi_{*} \beta = k[\PP^{1}]} \GW_{g, \beta}(X_{\Ban}) \, Q^{W_{2} \cdot \beta} \, q^{W_{1} \cdot \beta} \, y^{W_{3} \cdot \beta} \, e^{2 \pi i (\pi_{1}^{*}v_{1}) \cdot \beta} \, e^{2 \pi i (\pi_{2}^{*}v_{2}) \cdot \beta}
\]
where the sum is over $\beta \in H_{2}(X_{\Ban}, \ZZ)$ such that $\pi_{*} \beta = k[\PP^{1}]$, and where $D \cdot \beta$ denotes the homological pairing between $\beta$ and a divisor class $D \in H^{2}(X_{\Ban}, \CC)$. 
\end{defn}

In particular, degree zero ($k=0$) corresponds to the Gromov--Witten potentials for curve classes in the fibers of $\pi$. All such effective curves have vanishing intersection pairing with $\pi_{i}^{*}v_{i}$, so the elliptic variables do not appear. In an appendix of \cite{BryanBanana}, the author together with Jim Bryan prove that $\F_{g,0}(\Omega)$ is a meromorphic Siegel modular form of weight $2g-2$, in accordance with expectations from mirror symmetry.

\subsection{An Explicit Formula for $\F_{0,1}$}\label{sec:Jacobi forms and main thm in intro}

With much of the story for base degree zero being understood, we now turn to the case of base degree one. We are able to give a complete evaluation of the degree one, genus zero Gromov--Witten potential $\F_{0,1}$. To state our results, we use the following two weak Jacobi forms \cite{EichlerZagier}:
\begin{equation}
    \begin{split}
        & \phi_{-2,1}(\tau,z) = y^{-1}(1-y)^{2} \prod_{n=1}^{\infty} \frac{(1-yq^{n})^{2}(1-y^{-1}q^{n})^{2}}{(1-q^{n})^{4}} \\
        & \phi_{0,1}(\tau, z) = 4 \bigg( \frac{\vartheta_{2}(\tau, z)^{2}}{\vartheta_{2}(\tau,0)^{2}} + \frac{\vartheta_{3}(\tau, z)^{2}}{\vartheta_{3}(\tau,0)^{2}} + \frac{\vartheta_{4}(\tau, z)^{2}}{\vartheta_{4}(\tau,0)^{2}} \bigg).
    \end{split}
\end{equation}
 These both have index one and weights $-2$ and $0$, respectively. Note that $\phi_{0,1}$ is expressed in terms of the standard Jacobi theta functions $\vartheta_{2}, \vartheta_{3}, \vartheta_{4}$ defined in Appendix \ref{appendix: vanishing theorem}. Using the quasi-modular Eisenstein series of weight two,
 \[
 E_{2}(\tau) = 1 - 24 \sum_{n=1}^{\infty} \sum_{d | n} d q^{n},
 \]
 we define the following quasi-Jacobi form of weight zero and index one
 \begin{equation}\label{eqn: main QJac in intro}
\varphi(\tau, z) = \phi_{0,1}(\tau, z) - E_{2}(\tau) \phi_{-2,1}(\tau, z)
  \end{equation}
as well as its Fourier coefficients
\[
\varphi(\tau, z) = \sum_{n =0}^{\infty} \sum_{\ell \in \ZZ} c(n,\ell) q^{n} y^{\ell}.
\] 
The final ingredient we will need is a version of a theta series for the $E_{8}$ lattice, which will account for the sections of $X_{\Ban}$ over $\PP^{1}$. For $\Lambda = E_{8}(-1)$ with negative-definite intersection pairing $\langle \, , \rangle$, let $Q_{E_{8}}$ be the positive-definite Gram matrix. We define the Siegel--Jacobi theta series
\[
\Theta_{E_{8}}(\Omega; v_{1}, v_{2}) = \sum_{\lambda_{1}, \lambda_{2} \in \Lambda} Q^{-\frac{1}{2} \langle \lambda_{2}, \lambda_{2} \rangle} q^{-\frac{1}{2} \langle \lambda_{1}, \lambda_{1} \rangle}y^{- \langle \lambda_{1}, \lambda_{2} \rangle} e^{2 \pi i \langle v_{1}, \lambda_{1} \rangle} e^{2 \pi i \langle v_{2}, \lambda_{2} \rangle},
\]
which is an example of a weight four Siegel--Jacobi form of lattice index $\frac{1}{2}Q_{E_{8}}$, as introduced by Ziegler \cite{ZieglerJacobi}. 

\begin{introtheorem}\label{thm: Main F_0,1 Theorem Intro}
    The base degree one, genus zero Gromov--Witten potential of the banana manifold is given by 
    
    \begin{equation}
    \boxed{
            \F_{0,1}(\Omega; v_{1}, v_{2}) = (qQ)^{-\frac{1}{2}}\Theta_{E_{8}}(\Omega, v_{1}, v_{2}) \prod_{\substack{(m,n) \neq (0,0) \\ \ell \in \ZZ}} (1-Q^{m}q^{n}y^{\ell})^{-c(nm,\ell)}
            }
    \end{equation}
    where it is understood that the indicies $n$ and $m$ each range over non-negative integers. 
\end{introtheorem}

One key ingredient in the proof of Theorem \ref{thm: Main F_0,1 Theorem Intro} is the work of Kanazawa and Lau \cite{KanazawaLau}. They study the \emph{open} Gromov--Witten theory and mirror symmetry of a formal local neighbourhood of one of the twelve singular surface fibers of $\pi: X_{\Ban} \to \PP^{1}$. We denote their series of open Gromov--Witten invariants \cite[Theorem 5.6]{KanazawaLau} by $\Delta_{\KL}(\Omega)$. See Definition \ref{defn: KL generating series defn} and \eqref{eqn: KL's definition of logDeltaKL}. Consider the weight zero, index $m$ Hecke operator 
\[
(V_{m}\varphi)(\tau,z) = \frac{1}{m} \sum_{\substack{ ad=m \\ a, d > 0}} \sum_{b=0}^{d-1} \varphi\bigg( \frac{a \tau + b}{d}, az \bigg). 
\]
The function $V_{m} \varphi$ is a quasi-Jacobi form of weight zero and index $m$. We will prove the following, which may be of independent interest:
\begin{introtheorem}\label{thm:intro KL thm}
    The series $\Delta_{\KL}$ of Kanazawa--Lau admits an explicit description as
    \begin{equation*}
    \begin{split}
    \Delta_{\KL}(\Omega) & = \frac{q^{\frac{1}{24}}}{\eta(\tau)} \exp\bigg( \frac{1}{12} \sum_{m=1}^{\infty} Q^{m} (V_{m}\varphi)(\tau, z)\bigg) \\[7pt]
    & = \prod_{\substack{ (m,n) \neq (0,0) \\ \ell \in \ZZ}}\big(1-Q^{m}q^{n}y^{\ell}\big)^{-\frac{1}{12}c(nm,\ell)}
    \end{split}
    \end{equation*}
    where the Dedekind eta function is given by $\eta(\tau) = q^{\frac{1}{24}}\prod_{n=1}^{\infty}(1-q^{n})$. 
\end{introtheorem}

This formula looks structurally like a Borcherds lift of the quasi-Jacobi form $\frac{1}{12}\varphi(\tau,z)$, but as also remarked in \cite{KanazawaLau}, we are unaware of the full automorphic nature of $\Delta_{\KL}$. In terms of the Kanazawa--Lau series, the Gromov--Witten potential $\F_{0,1}$ can be expressed as
\[
\F_{0,1}(\Omega; v_{1}, v_{2}) = (qQ)^{-\frac{1}{2}} \Theta_{E_{8}}(\Omega; v_{1}, v_{2}) \Delta_{\KL}(\Omega)^{12}.
\]
Aside from the normalization prefactor, we have one factor of $\Delta_{\KL}$ for each singular fiber, while the Siegel--Jacobi theta function accounts for sections of $\pi$. Indeed, since smooth Abelian surfaces admit no rational curves, a stable map contributing to $\F_{0,1}$ has a unique horizontal component mapping isomorphically onto a section, and vertical components mapping to singular fibers.

\begin{remark}
    There is one specialization to a related geometry that is worth remarking on. A generic smoothing of $S \times_{\PP^{1}} S$ gives a Sch\"{o}en manifold $X_{\text{Sch}} = S \times_{\PP^{1}} S'$, which is the fiber product of two generic rational elliptic surfaces with disjoint sets of singular fibers. Applying the conifold transition formula \cite[Corollary B.1]{LiRuan2001}, the degree-one genus-zero Gromov--Witten potential for the Sch\"{o}en manifold is given by the specialization to $y=1$ (equivalently, $z=0$)
    \[
    \F_{0,1} |_{y=1} = \frac{\theta_{E_{8}}(q, v_{1})\theta_{E_{8}}(Q, v_{2})}{\eta(\tau)^{12} \eta(\rho)^{12}}.
    \]
    This is a weight $-2$ bi-Jacobi form for the $E_{8}$ lattice, in agreement with \cite{OberdieckPixtonEllipticFibrations}. In this formula, $\theta_{E_{8}}$ is the standard $E_{8}$ Jacobi theta function.  
\end{remark}

We also note that Leigh has results on the unweighted Donaldson--Thomas theory of the banana manifold in base degree-one, but for only a certain sector of fiber classes \cite{LeighBanana}. Restricting to these specific classes and applying the GW/DT correspondence, Theorem \ref{thm: Main F_0,1 Theorem Intro} is in agreement with Leigh, assuming a Behrend function identity, allowing the passage from unweighted to weighted invariants. 

\subsection{The Elliptic Transformation Law and Theta Decomposition}

In addition to the explicit formula for $\F_{0,1}$, we prove several more general structural theorems. In particular, we will prove the following elliptic transformation law:

\begin{introtheorem}\label{thm: elliptic transformation law}
    Let $\Lambda = E_{8}(-1)$ with negative-definite intersection pairing $\langle \,, \rangle$. The Gromov--Witten potentials $\F_{g,k}$ satisfy the functional equation
    \begin{equation*}
    \begin{split} 
     \F_{g,k}\big(\Omega \, ; \, & v_{1} + \tau \, \lambda_{1} + z \, \lambda_{2} +  \mu_{1} \,, \, v_{2} + z \,  \lambda_{1} + \rho \, \lambda_{2} +  \mu_{2}\big) \\[9pt]
    &= Q^{\frac{k}{2} \langle \lambda_{2}, \lambda_{2} \rangle} q^{\frac{k}{2} \langle \lambda_{1}, \lambda_{1} \rangle}y^{k \langle \lambda_{1}, \lambda_{2} \rangle} e^{2 \pi i k\langle v_{1}, \lambda_{1} \rangle} e^{2 \pi i k\langle v_{2}, \lambda_{2} \rangle} \F_{g,k}(\Omega; v_{1}, v_{2})
    \end{split}
    \end{equation*}
    for all $\lambda_{i}, \mu_{i} \in \Lambda$, $i=1,2$. 
\end{introtheorem}

Equivalently, the above functional equation can be interpreted as the elliptic transformation law of a Siegel--Jacobi form of lattice index $\frac{k}{2}Q_{E_{8}}$, as introduced by Ziegler \cite{ZieglerJacobi}. We will prove this theorem by studying the translation actions on the cohomology of $X_{\Ban}$ by the $E_{8} \times E_{8}$ family of sections.

For integers $k \geq 1$ consider the discriminant group $\Lambda/k \Lambda$. We define the following collection of shifted theta functions indexed by $\mu = (\mu_{1}, \mu_{2}) \in (\Lambda/k\Lambda)^{2}$:
\[
\Theta_{k, \mu}(\Omega; v_{1}, v_{2}) = \sum_{\substack{r_{1}, r_{2} \in \Lambda \\ r_{i} \equiv \mu_{i} \!\!\!\!\! \mod \!\! \,k\Lambda}}Q^{-\frac{1}{2k} \langle r_{2}, r_{2} \rangle} q^{-\frac{1}{2k} \langle r_{1}, r_{1} \rangle}y^{-\frac{1}{k} \langle r_{1}, r_{2} \rangle}e^{2 \pi i \langle v_{1}, r_{1}\rangle} e^{2 \pi i \langle v_{2}, r_{2}\rangle}.
\]
Consider the following quadratic form valued in $\QQ/\ZZ$:
\[
\bigg( \Lambda/k \Lambda \, ; \,\,\,\, [r] \mapsto -\frac{\langle r, r \rangle}{2k} \!\!\!\!\!\mod \!\ZZ \bigg).
\]
The $k^{16}$-component object $\bm{\Theta} = (\Theta_{k,\mu})_{\mu}$ is a holomorphic vector-valued Siegel--Jacobi form of weight four and lattice index $\frac{k}{2}Q_{E_{8}}$. In the notation of \cite[Section 2.2]{BruinierWesterholtRaum2015} its theta type is the dual Weil representation $(\rho_{\frac{k}{2}Q_{E_{8}}}^{(2)})^{\vee}$, associated with the above finite quadratic module.

\begin{introtheorem}\label{thm: Factorization Theorem}
    For all $g \geq 0$ and all $k \geq 1$ we have the following theta function decomposition of the Gromov--Witten potentials
    \[
    \F_{g, k}(\Omega; v_{1}, v_{2}) = \sum_{\mu \in (\Lambda/k\Lambda)^{2}} h_{g,k,\mu}(\Omega) \, \Theta_{k,\mu} (\Omega; v_{1}, v_{2})
    \]
    for uniquely determined formal series $h_{g,k,\mu}(\Omega)$. Specifically in the case of $k=1$ this decomposition is simply given by
    \[
    \F_{g, 1}(\Omega; v_{1}, v_{2}) = A_{g,\sigma}(\Omega) \, \Theta_{E_{8}}(\Omega; v_{1}, v_{2}),
    \]
    where we let $\sigma = B_{0} \times_{\PP^{1}} B_{0}$ be the zero-section of $\pi$, and define the Gromov--Witten potential for curve classes whose horizontal support is $\sigma$:
    \[
    A_{g, \sigma}(\Omega) = \sum_{\bm{d} \in \ZZ_{\geq 0}^{3}} \GW_{g, [\sigma] + \beta_{\bm{d}}}(X_{\Ban}) Q^{W_{2} \cdot ([\sigma] + \beta_{\bm{d}})} q^{W_{1} \cdot ([\sigma] + \beta_{\bm{d}})} y^{W_{3} \cdot ([\sigma] + \beta_{\bm{d}})}.
    \]
    Here, $\beta_{\bm{d}} = d_{1}[C_{1}] + d_{2}[C_{2}] + d_{3}[C_{3}]$ is a non-negative linear combination of the three classes of the banana curves. 
\end{introtheorem}

Unfortunately, we are currently unaware of a precise quasi-modular structure on the coefficient series $h_{g,k,\mu}$ in this expansion. Establishing the quasi-modularity of the Gromov--Witten potentials of Abelian surface fibrations with singular fibers of this type remains an interesting open question. See also \cite{OW26, Oberdieck2026Abelian} for related results. 

\subsection*{Acknowledgements}

The author is extremely grateful to Jim Bryan, Fran\c{c}ois Greer, Atsushi Kanazawa, Oliver Leigh, Georg Oberdieck, and Aaron Pixton for enlightening conversations about banana manifolds and modular forms over the years.

\subsection*{AI Disclosure}

Before consulting AI, the author had a short list of a few conjectural candidates for $\F_{0,1}$ that satisfied all known constraints. ChatGPT observed that exactly one of these formulas was closely related to the series $\Delta_{\KL}$ of Kanazawa--Lau \cite{KanazawaLau}, which immediately suggested a promising route to proving Theorem \ref{thm: Main F_0,1 Theorem Intro}. Beyond this suggestion, this is a human-written paper, though AI was helpful in clarifying ingredients in various proofs, in particular, with Proposition \ref{prop: technical obstruction theory proposition II}.

\section{The $E_{8} \times E_{8}$ Translation Action on the Banana Manifold}\label{sec: Cohomology, sections, translations, etc}

The main purpose of this section is to give a proof of the elliptic transformation law (Theorem \ref{thm: elliptic transformation law}) as well as the theta decomposition and its degree-one specialization (Theorem \ref{thm: Factorization Theorem}). It turns out that both results follow from the induced action on cohomology of the $E_{8} \times E_{8}$ translation actions on $X_{\Ban}$ by sections of $\pi$.  

\subsection{The Cohomology of a Rational Elliptic Surface}

Let $p: S \to \PP^{1}$ be a generic rational elliptic surface with a section and twelve nodal fibers. Denote by $[B_{0}], f \in H^{2}(S, \ZZ)$ the class of the zero section and class of a fiber of $p$, respectively. We have the orthogonal decomposition
\[
H^{2}(S, \ZZ) = \text{Span}_{\ZZ}([B_{0}], f) \stackrel{\perp}{\oplus} \Lambda
\]
where $\Lambda := E_{8}(-1) \subset H^{2}(S, \ZZ)$ denotes the Mordell-Weil group of sections of $p$. Define the following non-integral divisor class
\[
D_{0} = [B_{0}] + \tfrac{1}{2}f \in H^{2}(S, \QQ)
\] 
As described in \cite[Section 5.4]{OberdieckPixtonEllipticFibrations}, every element $\lambda \in \Lambda$ corresponds uniquely to a section $B_{\lambda}$ of $p$ with cohomology class
\[
[B_{\lambda}] = D_{0} - \tfrac{1}{2}( \langle \lambda, \lambda \rangle + 1) f + \lambda,
\]
where $\langle \cdot, \cdot \rangle$ is the negative-definite intersection form on $\Lambda$. Given $\lambda \in \Lambda$, we define the translation morphism
\[
t_{\lambda} : S \to S, \,\,\,\,\,\,\,\,\,\, s \mapsto s + B_{\lambda}(p(s))
\]
of fiberwise addition with the section $B_{\lambda}$. One can deduce the following from \cite[Section 5.4]{OberdieckPixtonEllipticFibrations}
\begin{lemma}\label{lemma: translation action on Si}
The induced action $t_{\lambda *}: H^{2}(S, \QQ) \to H^{2}(S, \QQ)$ is given by:
\begin{enumerate}
\item $t_{\lambda_{*}} D_{0} = D_{0} - \frac{1}{2}\langle \lambda, \lambda \rangle f + \lambda$
\item $t_{\lambda_{*}} \alpha =  \alpha -\langle \alpha, \lambda \rangle f$, for all $\alpha \in \Lambda$
\item $t_{\lambda *} f = f$
\end{enumerate}
\end{lemma}

\subsection{Translation Actions on the Banana Manifold}

To give a description of the divisor classes over $\QQ$ of the banana manifold we introduce the three rational divisors
\[
W_{1} = \pi_{1}^{*}D_{0}, \quad W_{2} = \pi_{2}^{*}D_{0}, \quad W_{3} = [\Delta^{\text{op}}]-W_{1} - W_{2}
\]
where $[\Delta^{\text{op}}]$ is the class of the anti-diagonal divisor. Letting $F$ be the class of a smooth fiber of $\pi$ we get
\[
H^{2}(X_{\Ban}, \QQ) = \text{Span}_{\QQ}(F, W_{1}, W_{2}, W_{3}) \oplus \pi_{1}^{*} \Lambda_{\QQ} \oplus \pi_{2}^{*} \Lambda_{\QQ}.
\]
For our purposes, we will not need an explicit description of divisor classes over $\ZZ$. 

Consider now an ordered pair $\lambda = (\lambda_{1}, \lambda_{2}) \in \Lambda^{2}$. As we saw above, we can associate to each $\lambda_{i}$ a section $B_{\lambda_{i}}$ of $p$. Consequently, this produces an $E_{8} \times E_{8}$ family of sections of $\pi$:
\[
\sigma_{\lambda_{1}, \lambda_{2}} = \pi_{1}^{-1}(B_{\lambda_{1}}) \cap \pi_{2}^{-1}(B_{\lambda_{2}}) = B_{\lambda_{1}} \times_{\PP^{1}} B_{\lambda_{2}},
\]
where each $\sigma_{\lambda_{1}, \lambda_{2}}$ is a $(-1,-1)$-curve in $X_{\Ban}$. Similar to the case of a rational elliptic surface, for each pair $\lambda = (\lambda_{1}, \lambda_{2})$ we get a translation action 
\[
T_{\lambda}: X_{\Ban} \to X_{\Ban}, \,\,\,\,\,\,\,\,\,\, x \mapsto x + \sigma_{\lambda_{1}, \lambda_{2}}(\pi(x))
\]
The fact that this is an automorphism of the threefold (despite non-integral fibers of $\pi_{1}$ and $\pi_{2}$) follows from \cite[Section 4.5]{BryanBanana}.

\begin{lemma}\label{lemma: translation action on X_Ban}
    The induced action $T_{\lambda *}: H^{2}(X_{\Ban},\QQ) \to H^{2}(X_{\Ban}, \QQ)$ satisfies the following conditions:
    \begin{enumerate}[(a)]
    \item $T_{\lambda *} (F) = F$
    \vskip1ex
    \item $T_{\lambda *} (W_{i}) = W_{i} - \frac{1}{2}\langle \lambda_{i}, \lambda_{i} \rangle F + \pi_{i}^{*}\lambda_{i}$, (for $i=1,2$)
    \vskip1ex
    \item $T_{\lambda *}(W_{3}) = W_{3} - \langle \lambda_{1}, \lambda_{2} \rangle F + \pi_{1}^{*}\lambda_{2}+\pi_{2}^{*}\lambda_{1}$
    \vskip1ex
    \item $T_{\lambda *} (\pi_{i}^{*} \alpha_{i}) = \pi_{i}^{*} \alpha_{i} -\langle \alpha_{i}, \lambda_{i} \rangle F$, for all $\alpha_{i} \in \Lambda$, and $i=1,2$
    \vskip1ex
    \item $T_{\lambda *} ([\Delta^{\op}]) = [\Delta^{\op}] -\frac{1}{2} \langle \lambda_{1} + \lambda_{2}, \lambda_{1} + \lambda_{2} \rangle F + \pi_{1}^{*}\lambda_{1}+\pi_{1}^{*}\lambda_{2}+\pi_{2}^{*}\lambda_{1}+\pi_{2}^{*}\lambda_{2}$
\end{enumerate}
\end{lemma}

In particular, note that it follows from (e) that setting $\lambda_{2}=-\lambda_{1}$
\[
T_{(\lambda_{1}, -\lambda_{1})*}[\Delta^{\op}] = [\Delta^{\op}],
\]
which is in accordance with the behaviour of the anti-diagonal as a divisor. 

\begin{proof}
The morphism $T_{\lambda}$ is a lift of the translation morphisms $t_{\lambda_{i}}$ from the previous section, as described by the following commutative diagrams
\begin{equation}\label{eqn: Comm diag transl}
\begin{tikzcd}[column sep=2.5cm]
X_{\Ban} \arrow[r, "T_{\lambda}"] \arrow[d, "\pi_{1}"'] & X_{\Ban} \arrow[d, "\pi_{1}"] \\
S \arrow[r, "t_{\lambda_{1}}"'] & S
\end{tikzcd}
\,\,\,\,\,\,\,\,\,\,\,\,\,\,\,\,\,\,\,
\begin{tikzcd}[column sep=2.5cm]
X_{\Ban} \arrow[r, "T_{\lambda}"] \arrow[d, "\pi_{2}"'] & X_{\Ban} \arrow[d, "\pi_{2}"] \\
S \arrow[r, "t_{\lambda_{2}}"'] & S
\end{tikzcd}
\end{equation}
It follows that we have
\begin{equation}
T_{\lambda *} \circ \pi_{1}^{*} = \pi_{1}^{*} \circ t_{\lambda_{1}*}, \qquad T_{\lambda *} \circ \pi_{2}^{*} = \pi_{2}^{*} \circ t_{\lambda_{2}*}.
\end{equation}
The action of $t_{\lambda_{i}*}$ from Lemma \ref{lemma: translation action on Si} then proves (a), (b), and (d). 

Let $S^{\circ}$ be the relative smooth locus of $p$. The open set $U = S^{\circ} \times_{\PP^{1}} S^{\circ}$ of $X_{\Ban}$ is the relative smooth locus of $\pi$ and is a group scheme over $\PP^{1}$ with identity $\sigma = \sigma_{0,0}$. Its complement is the union of the twelve banana configurations, which is codimension two, so this implies that restriction identifies $\Pic(X_{\Ban})$ with $\Pic(U)$. Letting $s: U \to S^{\circ}$ denote the addition morphism, we then have $s^{*}f = F$ and $s^{*}B_{0} = [\Delta^{\op}]$. For $\gamma \in \Lambda$, we consider the line bundle $L = \OO_{S}(\gamma)$ and set
\[
M = s^{*}L \otimes (\pi_{1}^{*}L \otimes \pi_{2}^{*}L)^{-1}.
\]
Since $\deg(L|_{S_{\eta}}) = \gamma \cdot f = 0$, where $S_{\eta}$ is a generic elliptic fiber, by the see-saw principle we have $M|_{U_{\eta}} \cong \OO_{U_{\eta}}$ together with a trivializing section of $M|_{U_{\eta}}$ whose divisor is supported in fibers of $\pi$. Each such fiber is irreducible, so $c_{1}(M)$ is a multiple of $F$. Along $\sigma$ all three maps $s, \pi_{1}, \pi_{2}$ agree with the zero section $B_{0}$ which implies that 
\[
\deg(M |_{\sigma}) = - \gamma \cdot B_{0} = 0.
\]
Since $F \cdot \sigma =1$, it follows that $c_{1}(M)=0$ which implies $s^{*}\gamma = \pi_{1}^{*} \gamma + \pi_{2}^{*} \gamma$. Set $\gamma = \lambda_{1} + \lambda_{2}$. Since $s \circ T_{\lambda} = t_{\gamma} \circ s$ on $U$, Lemma \ref{lemma: translation action on Si} gives 
\[
T_{\lambda *} [\Delta^{\op}] = s^{*} t_{\gamma *} [B_{0}] = [\Delta^{\op}] - \tfrac{1}{2} \langle \gamma, \gamma \rangle F + \pi_{1}^{*} \gamma + \pi_{2}^{*} \gamma.
\]
This proves (e), and (c) then follows easily from (b) and (e).     
\end{proof}

\subsection{Proof of the Elliptic Transformation Law}

We are now prepared to prove that $\F_{g,k}$ satisfies the elliptic transformation law in Theorem \ref{thm: elliptic transformation law}. As above, let $\lambda = (\lambda_{1}, \lambda_{2}) \in \Lambda^{2}$, and we remind the reader that $\langle \, , \rangle$ denotes the negative-definite pairing on $\Lambda$, whereas $D \cdot \beta$ is the intersection pairing on the threefold $X_{\Ban}$.

\begin{proof}
We begin by observing that because $T_{\lambda}$ is an automorphism of $X_{\Ban}$, it follows
\[
\GW_{g, T_{\lambda*}\alpha}(X_{\Ban}) = \GW_{g, \alpha}(X_{\Ban}),
\]
for all classes $\alpha \in H_{2}(X_{\Ban}, \ZZ)$. We can then express the Gromov--Witten potentials as
\begin{equation*}
\begin{split}
\F_{g,k}(\Omega ; v_{1}, v_{2}) & = \sum_{\pi_{*} \alpha = k[\PP^{1}]} \GW_{g, \alpha}(X_{\Ban}) \, Q^{W_{2} \cdot \alpha} \, q^{W_{1} \cdot \alpha} \, y^{W_{3} \cdot \alpha} \, e^{2 \pi i (\pi_{1}^{*} v_{1}) \cdot \alpha} \, e^{2 \pi i (\pi_{2}^{*} v_{2}) \cdot \alpha}\\
&= \sum_{\pi_{*} \alpha = k[\PP^{1}]} \GW_{g, T_{\lambda *}\alpha}(X_{\Ban}) \, Q^{W_{2} \cdot \alpha} \, q^{W_{1} \cdot \alpha} \, y^{W_{3} \cdot \alpha} \, e^{2 \pi i (\pi_{1}^{*} v_{1}) \cdot \alpha} \, e^{2 \pi i (\pi_{2}^{*} v_{2}) \cdot \alpha}
\end{split}
\end{equation*}
To re-index the sum, let $\beta = T_{\lambda*}\alpha$, and note that because $\pi \circ T_{\lambda} = \pi$, we know that $\beta$ is also a degree $k$ curve class over $\PP^{1}$. It follows that
\begin{equation*}
\begin{split}
&\F_{g,k}(\Omega ; v_{1}, v_{2}) \\
&= \sum_{\pi_{*} \beta = k[\PP^{1}]} \GW_{g, \beta}(X_{\Ban}) \, Q^{W_{2} \cdot T^{-1}_{\lambda *}\beta} \, q^{W_{1} \cdot T^{-1}_{\lambda *}\beta} \, y^{W_{3} \cdot T^{-1}_{\lambda *}\beta} \, e^{2 \pi i (\pi_{1}^{*} v_{1}) \cdot T^{-1}_{\lambda *}\beta} \, e^{2 \pi i (\pi_{2}^{*} v_{2}) \cdot T^{-1}_{\lambda *}\beta}\\
&= \sum_{\pi_{*} \beta = k[\PP^{1}]} \GW_{g, \beta}(X_{\Ban}) \, Q^{T_{\lambda *} W_{2} \cdot \beta} \, q^{T_{\lambda *} W_{1} \cdot \beta} \, y^{T_{\lambda *}W_{3} \cdot \beta} \, e^{2 \pi i T_{\lambda *} (\pi_{1}^{*} v_{1}) \cdot \beta} \, e^{2 \pi i T_{\lambda *} (\pi_{2}^{*} v_{2}) \cdot \beta}
\end{split}
\end{equation*}
We therefore have $T_{\lambda *}$ acting on divisor classes, which allows us to apply Lemma \ref{lemma: translation action on X_Ban}. Moreover, noting that $F \cdot \beta = k$ for $\beta$ a curve class of degree $k$ over $\PP^{1}$, we can write
\begin{equation*}
\begin{split}
& \F_{g,k}(\Omega; v_{1}, v_{2}) = Q^{-\frac{k}{2} \langle \lambda_{2}, \lambda_{2} \rangle}q^{-\frac{k}{2} \langle \lambda_{1}, \lambda_{1} \rangle} y^{-k \langle \lambda_{1}, \lambda_{2} \rangle}e^{-2 \pi i k \langle v_{1}, \lambda_{1} \rangle} e^{-2 \pi i k \langle v_{2}, \lambda_{2} \rangle} \\
&\cdot \sum_{\pi_{*} \beta = k[\PP^{1}]} \GW_{g, \beta}(X_{\Ban}) \, Q^{(W_{2} + \pi_{2}^{*}\lambda_{2})\cdot \beta} \, q^{(W_{1} + \pi_{1}^{*}\lambda_{1})\cdot \beta} \, y^{(W_{3} + \pi_{2}^{*}\lambda_{1} + \pi_{1}^{*}\lambda_{2})\cdot \beta} \, e^{2 \pi i (\pi_{1}^{*} v_{1}) \cdot \beta} \, e^{2 \pi i (\pi_{2}^{*} v_{2}) \cdot \beta}
\end{split}
\end{equation*}
Rearranging this equation and observing that
\[
Q^{\pi_{2}^{*}\lambda_{2} \cdot \beta} = e^{2 \pi i \rho \pi_{2}^{*}\lambda_{2} \cdot \beta}, \quad q^{\pi_{1}^{*}\lambda_{1}\cdot \beta} = e^{2 \pi i \tau \pi_{1}^{*}\lambda_{1}\cdot \beta}, \quad y^{(\pi_{2}^{*}\lambda_{1} + \pi_{1}^{*}\lambda_{2})\cdot \beta} = e^{2 \pi i z (\pi_{2}^{*}\lambda_{1} + \pi_{1}^{*}\lambda_{2})\cdot \beta}
\]
we indeed see that we have induced the following transformation on the elliptic variables:
\[
v_{1} \mapsto v_{1} + \tau \lambda_{1} + z \lambda_{2} \in \Lambda_{\CC}, \qquad v_{2} \mapsto v_{2} + \rho \lambda_{2} + z \lambda_{1} \in \Lambda_{\CC}
\]
Finally, note that adding integral elements $\mu_{1}, \mu_{2} \in \Lambda$ to $v_{1}, v_{2}$, respectively, leaves the generating series invariant. This completes the proof. 
\end{proof}

\subsection{The Theta Decomposition}

A consequence of the elliptic transformation law is the theta function decomposition in Theorem \ref{thm: Factorization Theorem}. 

\begin{proof}[Proof of Theorem \ref{thm: Factorization Theorem}]

In the formal sum defining $\F_{g,k}$, we group the terms according to the two linear functionals $\alpha \mapsto (\pi_{i}^{*} \alpha) \cdot \beta$ on $\Lambda$. The unimodularity of $\Lambda$ identifies each pair of functionals uniquely with a tuple $r = (r_{1}, r_{2}) \in \Lambda^{2}$, resulting in the formal Fourier expansion 
\[
\F_{g,k}(\Omega; v_{1}, v_{2}) = \sum_{r \in \Lambda^{2}} a_{r}(\Omega) \chi_{r}(v), \qquad \chi_{r}(v) := e^{2 \pi i \langle v_{1}, r_{1}\rangle } \, e^{2 \pi i \langle v_{2}, r_{2}\rangle }.
\]
If we define the following bilinear expression
\[
b_{\Omega}(r, \lambda) = \tau \langle r_{1}, \lambda_{1} \rangle + z \langle r_{1}, \lambda_{2} \rangle + z\langle r_{2}, \lambda_{1} \rangle + \rho \langle r_{2}, \lambda_{2} \rangle
\]
in terms of the $2\times 2$ matrix $\Omega$ in the Siegel upper-half plane \eqref{eqn: Siegel upper half variables}, then the elliptic transformation induces
\[
\chi_{r}(v + \Omega \lambda) = e^{2 \pi i b_{\Omega}(r, \lambda)} \chi_{r}(v), 
\]
where $\Omega \lambda$ is viewed as a matrix product. Applying the elliptic transformation law (Theorem \ref{thm: elliptic transformation law}) with $\mu=0$ to the above Fourier expansion, we see
\[
\sum_{r \in \Lambda^{2}} a_{r}(\Omega) e^{2 \pi i b_{\Omega}(r, \lambda)} \chi_{r}(v) = e^{2 \pi i \big(\frac{k}{2} B_{\Omega}(\lambda)\big)} \sum_{r \in \Lambda^{2}} a_{r}(\Omega) \chi_{r + k \lambda}(v)
\]
where $B_{\Omega}(\lambda) = b_{\Omega}(\lambda, \lambda)$. Comparing the coefficients of $\chi_{r + k\lambda}(v)$ on both sides yields
\[
a_{r+k\lambda}(\Omega) e^{2 \pi i b_{\Omega}(r+k\lambda, \lambda)} = a_{r}(\Omega) \, e^{2 \pi i \big(\frac{k}{2} B_{\Omega}(\lambda)\big)}.
\]
Bilinearity of $b_{\Omega}$ together with the quadratic identity
\[
B_{\Omega}(r + k\lambda) = B_{\Omega}(r) + 2k b_{\Omega}(r, \lambda) + k^{2} B_{\Omega}(\lambda)
\]
immediately gives
\[
a_{r+k\lambda}(\Omega) e^{2 \pi i \big(\frac{1}{2k} B_{\Omega}(r+k\lambda)\big)} = a_{r}(\Omega) e^{2 \pi i \big(\frac{1}{2k} B_{\Omega}(r)\big)}
\]
which says that the quantity on the right-hand side depends only on the coset of $r$ modulo $k\Lambda^{2}$. Defining this quantity to be $h_{g,k,\mu}(\Omega)$ for $\mu = [r]$, grouping the Fourier expansion by these cosets gives the stated theta decomposition and uniqueness. The final claim in the case of $k=1$ follows from a simple computation, noting that $h_{g,1,0} = A_{g, \sigma}$ and $\Theta_{1,0} = \Theta_{E_{8}}$. 
\end{proof}

\section{Genus Zero Maps and Toric Caps}

Having proven Theorem \ref{thm: Factorization Theorem}, the next step towards proving Theorem \ref{thm: Main F_0,1 Theorem Intro} is to compute $A_{0,\sigma}$. We do this by reducing the problem to a known count in open Gromov--Witten theory of a neighbourhood of a singular fiber \cite{KanazawaLau}, and then using an open-closed correspondence \cite{CCLT}. The main goal of this section is to prove the following:

\begin{thm}\label{thm: A-KL GW theorem in main body}
    The generating series of genus-zero Gromov--Witten invariants of $X_{\Ban}$ in classes $[\sigma]+\beta_{\bm{d}}$ is given by
    \[
   A_{0,\sigma}(\Omega) = (qQ)^{-\frac{1}{2}}\,\Delta_{\KL}(\Omega)^{12}. 
    \]
    Here $\Delta_{\KL}$ is the generating series of one-disk open Gromov--Witten invariants of a Lagrangian torus inside a neighbourhood of a singular fiber of $\pi : X_{\Ban} \to \PP^{1}$ (see Definition \ref{defn: KL generating series defn}).
\end{thm}

\subsection{The Periodic Toric Model}\label{sec: The Periodic Toric Model}
Consider the lattice $N_{\text{tor}} = \ZZ^{3}$ with rays $v_{a,b} = (a,b,1)$. We define the infinite fan $\Sigma$ with maximal cones
\[
\langle v_{a,b}, v_{a+1,b}, v_{a,b+1} \rangle, \qquad \langle v_{a+1,b}, v_{a,b+1}, v_{a+1,b+1} \rangle
\]
for all $(a, b) \in \ZZ^{2}$. The resulting smooth toric threefold $X_{\Sigma}$ is of infinite-type, and it is Calabi--Yau since all generators have height-one. The height character gives a holomorphic function $w : X_{\Sigma} \to \CC$, and the central fiber is a locally-finite union
\[
w^{-1}(0) = \bigcup_{a,b \in \ZZ^{2}} D_{a,b}
\]
where $D_{a,b}$ is the toric divisor associated to the ray $v_{a,b}$. On the dense torus we use coordinates $(\zeta_{1}, \zeta_{2}, w)$, where the height character $w$ arises as the third component. We then define the deck transformations
\[
(\zeta_{1}, \zeta_{2}, w) \mapsto (w^{k}\zeta_{1}, w^{\ell}\zeta_{2}, w) \qquad (k,\ell) \in \ZZ^{2}.
\]

\begin{lemma}[\textbf{Local Analytic Model}]
\label{lemma: local analytic model}
Let $r_{1}, \ldots, r_{12} \in \PP^{1}$ be the locations of the singular fibers of the Abelian surface fibration $\pi : X_{\Ban} \to \PP^{1}$. For a sufficiently small disk $D_{j}$ around $r_{j}$ with local coordinate $w_{j}$, there is an analytic covering
\[
\rho_{j}: \mathcal{Y}_{j} \to X_{\Ban}|_{D_{j}}, \qquad \mathcal{Y}_{j} := w^{-1}(w_{j}(D_{j}))\subset X_{\Sigma}^{\an}, \qquad \Deck(\rho_{j}) = \ZZ^{2}.
\]
It preserves height, takes the section $\gamma_{0}(w_{j}) = (1, 1, w_{j})$ with $\gamma_{0}(0) \in D_{0,0}^{\circ}$ (the dense torus orbit) to $\sigma$, and over $D_{j}^{*}$ is the quotient homomorphism
\[
(\CC^{*})^{2} \to (\CC^{*}/ w_{j}^{\ZZ})^{2}.
\]
It follows that the two infinitesimal torus fields are identified with the invariant Lie fields of the Abelian fibration on the overlap. Along the identity $\sigma$, this identifies their Lie frame with the normal bundle $N = N_{\sigma/X_{\Ban}}$. 
\end{lemma}

\begin{proof}
    The rational elliptic surface $S$ in the construction of $X_{\Ban}$ has a nodal fiber at $r_{j}$. Its Weierstrass coefficients $g_{2}, g_{3}$ are units, and the discriminant has a simple zero at $r_{j}$. The convergent expansion of the $j$-function
    \[
    j(q) = q^{-1} + 744 + \cdots
    \]
    determines a holomorphic Tate parameter $q=w_{j}$ with a simple zero at $r_{j}$ \cite{TateNonArchimedean}. Let $G_{2}(q), G_{3}(q)$ be the resulting Tate coefficients. The ratios
    \[
    A = \frac{g_{2}}{G_{2}(q)}, \qquad B = \frac{g_{3}}{G_{3}(q)}
    \]
    satisfy the relation $A^{3} = B^{2}$. Choose a holomorphic unit $u$ with $u^{4}=A$ on the disk. Replacing $u$ by $iu$ if necessary, gives $u^{6}=B$. The resulting scaling identifies the families, including their sections and nodal fibers. The unfolded Tate family has a free analytic $\ZZ$-quotient \cite[Remark 2.2]{ArguzTateCurve}, and its fiber square has the periodic conifold charts of \cite[Section 5.1]{KanazawaLau}.

    We identify $D_{j}$ with the base of the toric model via the Tate parameter $w_{j}$ such that the projection $\mathcal{Y}_{j} \to D_{j}$ is given by $w_{j}^{-1} \circ w$, and so $w|_{\mathcal{Y}_{j}} = w_{j} \circ \pi \circ \rho_{j}$. In a chart where the fibered product has the local equation $xy = x'y' = w$, the blowups of $(x-x', y-y')$ and $(x',y)$ both give the graph closure of the image-line map of 
    \[
    \begin{pmatrix}
    x & x' \\
    y' & y
    \end{pmatrix},
    \]
    hence, they give the same small resolution. In terms of the torus coordinates above, set $x = \zeta_{1}, y' = w/\zeta_{2}$. The subdivision corresponding to the blowup is then $a+b=1$, which is the correct diagonal.
\end{proof}

\subsection{The Open Gromov--Witten Theory of a Lagrangian Torus}

For computational convenience, we will work in finite-type open toric exhaustions $V \subset X_{\Sigma}$ obtained by choosing a sufficiently large positive integer $R$ and restricting the periodic triangulation to lattice squares $[-R,R]^{2} \subset \ZZ^{2}$ provided that $D_{0,0} \subset V$. Fixing a toric K\"{a}hler form, choose a regular moment map fiber $L \subset V$, which is a real compact three-torus. By \cite[Proposition 3.5]{KanazawaLau} it suffices to work with $L$, as opposed to an SYZ Lagrangian fiber. Let $H_{2}(V, L; \ZZ)$ denote the homology of $V$ relative to the torus $L$. The basic disk class $b_{0} \in H_{2}(V, L; \ZZ)$ meets $D_{0,0}$ transversely in one point and meets no other toric surface. It therefore has Maslov index two. The boundary map
\[
\partial : H_{2}(V, L; \ZZ) \to H_{1}(L, \ZZ) \cong N_{\text{tor}}
\]
sends $b_{0}$ to $v_{0,0}$. Let $\alpha \in H_{2}(V, \ZZ)$ be the compact effective class of a tree of spheres. It has Chern number zero, and clearly $\partial \alpha =0$ since it has no boundary in $L$. Therefore, $b_{0} + \alpha$ also has Maslov index two.

\begin{figure}[htbp]
    \centering
    \includegraphics[width=1 \textwidth]{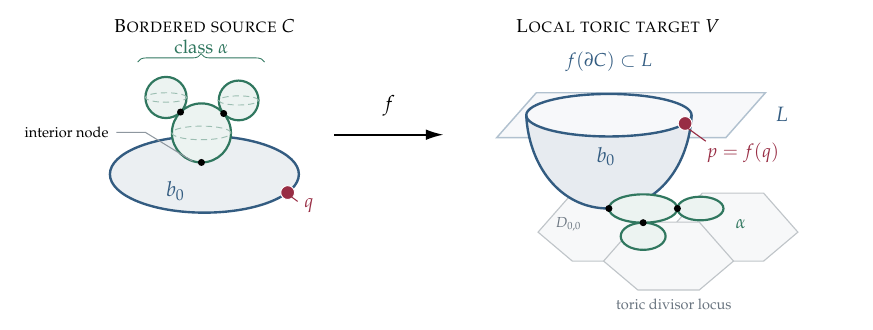}
    \caption{A stable bordered holomorphic map into $(V, L)$.}
    \label{fig:contours KL}
    \end{figure}

\begin{defn}
    Let $\mathcal{M}^{\opp}_{\alpha}(V) := \overline{\mathcal{M}}^{\opp}_{0,1}(V, b_{0} + \alpha)$ be the Kuranishi moduli space of genus zero stable bordered holomorphic maps with one marked boundary point:
    \[
    f: (C, \partial C, q) \to (V, L).
    \]
    By this we mean the following: $C$ is a connected curve consisting of a disk with boundary point $q$, and a (possibly empty) tree of spheres attached at an interior point. We insist that $f(\partial C) \subset L$, $f_{*}[C, \partial C] = b_{0} + \alpha$, and $f$ has finite automorphisms. See Figure \ref{fig:contours KL} for a illustration of this situation. 
\end{defn}

\begin{defn}\label{defn: Open GW KL Defn}
    Let $\ev_{L}: \mathcal{M}^{\opp}_{\alpha}(V) \to L$ be the evaluation map at the marked boundary point, and let $[\pt]$ denote the point class in $L$. With the standard toric spin orientation, the open Gromov--Witten invariant in genus-zero and class $b_{0} + \alpha \in H_{2}(V, L; \ZZ)$ is given by
    \[
    n_{b_{0} + \alpha} = \int_{[\mathcal{M}^{\opp}_{\alpha}(V)]^{\vir}} \ev_{L}^{*}[\pt].
    \]
\end{defn}

\noindent These numerical invariants are well-defined since both the virtual real dimension of $\mathcal{M}^{\op}_{\alpha}$ and the real codimension of the pullback of the point class on $L$ are three.    

Recall that any effective class supported in the fibers of $\pi : X_{\Ban} \to \PP^{1}$ can be expressed as a non-negative linear combination of the banana curves
\[
\beta_{\bm{d}} = d_{1}[C_{1}] + d_{2}[C_{2}] + d_{3}[C_{3}], \qquad \bm{d} = (d_{1}, d_{2}, d_{3}) \in \ZZ_{\geq 0}^{3}. 
\]
Using the covering map of Lemma \ref{lemma: local analytic model}, given a class $\alpha \in H_{2}(V, \ZZ)$ let us write $\pr(\alpha) = \beta_{\bm{d}}$ for its projection to a fiber class on $X_{\Ban}$. 

\begin{defn}\label{defn: KL generating series defn}
    Kanazawa--Lau introduce the following generating series of basic-disk open Gromov--Witten invariants
    \[
    \Delta_{\KL}(\Omega) = \sum_{\bm{d} \in \ZZ_{\geq 0}^{3}} \bigg(\sum_{\pr(\alpha) = \beta_{\bm{d}}} n_{b_{0}+ \alpha}\bigg) t^{\bm{d}}
    \]
    where $t^{\bm{d}}$ is the monomial $q^{d_{1}}Q^{d_{2}}y^{d_{3}-d_{1}-d_{2}}$ and we recall that $Q, q, y$ are Fourier variables associated to $\Omega \in \HH_{2}$, as in Section \ref{sec: GW sec in intro}. Note that if we define formal variables $Q_{1} = qy^{-1}, Q_{2} = Qy^{-1}, Q_{3} = y$, then the monomial above is $t^{\bm{d}} = Q_{1}^{d_{1}}Q_{2}^{d_{2}}Q_{3}^{d_{3}}$.
\end{defn}

In order for this generating series to be well-defined, the sum in the coefficient of each monomial $t^{\bm{d}}$ must be finite. The following lemma shows that we can choose a sufficiently large $V$ for each coefficient such that this is the case. Moreover, by \cite[Proposition 3.9]{KanazawaLau}, for each fixed $\alpha \in H_{2}(V, \ZZ)$ the invariant $n_{b_{0}+\alpha}$ stabilizes under sufficiently large enlargements of $V$, so the generating series itself is unaffected by this choice. 

\begin{lemma}\label{lemma: toric exhaustion}
    Fix an effective class $\beta_{\bm{d}}$. Only finitely many classes $\alpha$ with $\pr(\alpha) = \beta_{\bm{d}}$ occur as sphere-classes of stable bordered maps of class $b_{0} + \alpha$. A single sufficiently large toric exhaustion $V$ contains all such maps. For $\beta_{\bm{d}} =0$, the only possibility is $\alpha =0$. 
\end{lemma}

\begin{proof}
   Let $A$ be an integral ample divisor on $X_{\Ban}$, and set $k= A \cdot \beta_{\bm{d}}$. Let $\mathcal{G}$ be the incidence graph of the central surfaces $D_{v}$ for $v \in \ZZ^{2}$, and put
   \[
   B_{k} = \{ v \in \ZZ^{2} \, : \, d_{\mathcal{G}}(v, (0,0)) \leq k \}, \qquad \quad S_{k} = \bigcup_{v \in B_{k}} D_{v}
   \]
   where $d_{\mathcal{G}}(v,w)$ is the graph distance, i.e. the minimum number of edges in a path from $v$ to $w$. Each edge of $\mathcal{G}$ changes each lattice coordinate by at most one, so $B_{k} \subset [-k,k]^{2} \cap \ZZ^{2}$. 
   
   Consider a bordered stable map $f$ representing the class $b_{0} + \alpha$ satisfying $\pr(\alpha) = \beta_{\bm{d}}$. If its sphere tree is non-empty, the tree lies in $w^{-1}(0)$ and attaches at the unique point where the basic disk meets $D_{0,0}$. In particular, by stability, a non-empty tree cannot have all components constant. Let $R_{1}, \ldots, R_{N}$ be the non-constant sphere components. The covering maps each of them to a non-constant curve, so 
   \[
   k = \sum_{i=1}^{N} A \cdot \pr(f_{*}
   [R_{i}]) \geq N.
   \]
   For each $i$, we choose $v_{i}$ such that $f(R_{i}) \subset D_{v_{i}}$. Along the path from the disk to $R_{i}$, the first non-constant sphere lies in $D_{0,0}$ and consecutive non-constant spheres have images that meet. Thus $d_{\mathcal{G}}(v_{i}, (0,0)) \leq N-1$. Every contracted sphere has the same image as a point on some non-constant component, so the entire tree lies in $S_{k}$. In particular, if $k=0$ then the tree is empty and $\alpha =0$. 

   Let $\mathcal{E}_{k}$ be the finite set of torus-invariant boundary curves of the complete toric surfaces $D_{v}$ for $v \in B_{k}$. Degenerating the sphere cycles within their respective surfaces to effective torus-invariant cycles yields a non-negative integer linear combination
   \[
   \alpha = \sum_{E \in \mathcal{E}_{k}} d_{E} [E].
   \]
   For each $E$, the integer $m_{E} = A \cdot \pr(E)$ is positive since the covering does not contract $E$. Since $\sum_{E} d_{E} m_{E} = k$, only finitely many tuples, and therefore finitely many classes $\alpha$, can occur. Moreover, the square toric exhaustion with $R=k+1$ contains every cone having the ray of some $D_{v}$, $v \in B_{k}$ as a face. Its toric open therefore contains all of $S_{k}$ and the basic disk, giving a single toric exhaustion for all the maps in question. 
\end{proof}

\subsection{CCLT's Toric Cap}

It turns out there is a related paradigm where we can recover the basic-disk invariants $n_{b_{0} + \alpha}$ in a different manner. Fix a sufficiently large toric exhaustion $V$ as described in Lemma \ref{lemma: toric exhaustion}. The construction of Chan--Cho--Lau--Tseng \cite[Construction 6.1, Proposition 6.5]{CCLT} is to compactify $V \subset \overline{V}$ by adding to the fan $\Sigma_{V}$ the ray along
\[
-v_{0,0} = (0,0,-1)
\]
opposite $v_{0,0}$. Denote the new divisor by $D_{\infty}$. Note that the compactification $\overline{V}$ depends on the initial choice of $v_{0,0}$. In particular, $\overline{V}$ is in general a toric orbifold, whose coarse space is not smooth. Keeping only the cones defining $V$ together with the ray associated to $-v_{0,0}$ we get a smooth open subvariety $W \subset \overline{V}$
\[
W = V \cup ((\CC^{*})^{2} \times \PP^{1}_{w}), \qquad V \cap ((\CC^{*})^{2} \times \PP^{1}_{w}) = (\CC^{*})^{2} \times \mathbb{A}^{1}_{w}.
\]
The height function now extends to a map $w : W \to \PP^{1}$ and 
\[
w^{-1}\big( \PP^{1} \setminus\{0,\infty\} \big) = (\CC^{*})^{2} \times (\PP^{1}_{w} \setminus\{0,\infty\}).
\]
We then define, respectively, the following point of $w^{-1}\big( \PP^{1} \setminus\{0,\infty\} \big)$ and curve in $W$:
\[
p = (1, 1, a^{*}), \qquad H = \{(1, 1)\} \times \PP^{1}.
\]
Let $h = [H] \in H_{2}(W, \ZZ)$. If $b_{\infty}$ is the new basic disk class (which meets $D_{\infty}$ transversely in one point) then note that in relative homology we have $h = b_{0} + b_{\infty}$, and $\partial b_{\infty} = - \partial b_{0}$. So we are gluing two basic disk classes $b_{0}, b_{\infty}$ to get the class of a sphere $H \cong \PP^{1}$. Letting $L$ be the regular moment map Lagrangian torus containing $p$, we see that the boundaries of the two disks are glued along $L$. We refer to this as the \emph{toric cap}. 

\begin{figure}[htbp]
    \centering
    \includegraphics[width=0.9 \textwidth]{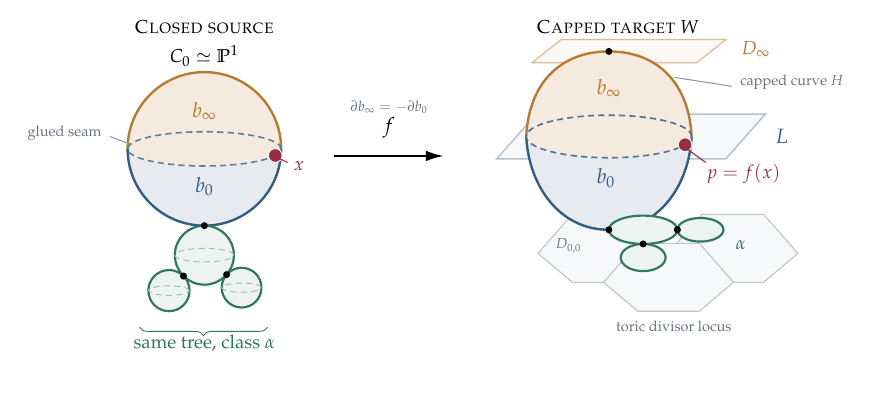}
    \caption{The toric cap and stable map construction of CCLT.}
    \label{fig:contours CCLT}
    \end{figure}

The Mayer--Vietoris sequence implies $H_{2}(W, \ZZ) = H_{2}(V, \ZZ) \oplus \ZZ h$. Let $\alpha \in H_{2}(V, \ZZ)$ be an effective compact curve class, viewed in $H_{2}(W, \ZZ)$, and denote by
\[
\mathcal{M}^{\cl}_{\alpha}(W) := \overline{\mathcal{M}}_{0,1}(W, h+\alpha)
\]
the ordinary genus zero moduli space of stable maps with one marked point and representing the class $h + \alpha \in H_{2}(W, \ZZ)$. We get an evaluation map corresponding to the one marked point
\[
\text{ev} : \mathcal{M}^{\cl}_{\alpha}(W) \to W.
\]

\begin{defn}
    Using the evaluation map together with the regular embedding $i_{p}: \{p\} \hookrightarrow W$, we define the following incidence stack as a fibered product
    \[
    \mathcal{C}_{\alpha} := \mathcal{M}^{\cl}_{\alpha}(W) \times_{W} \{p\} 
    \]
    parameterizing constrained stable maps of genus zero with unique marked point mapping to $p$. 
\end{defn}

According to \cite[Lemma 6.7, proof of Theorem 6.12]{CCLT} the image of every stable map in the incidence stack
\[
\overline{\mathcal{M}}_{0,1}(\overline{V}, h+\alpha) \times_{\overline{V}} \{p\}
\]
is the union of the toric cap $H$ and the image of a possibly empty tree of rational curves mapped to $V$. Since all these images lie in $W$, the inclusion $W \hookrightarrow \overline{V}$ identifies $\mathcal{C}_{\alpha}$ with the full incidence stack above. Hence, $\mathcal{C}_{\alpha}$ is a proper Deligne--Mumford stack. We define the induced virtual class on $\mathcal{C}_{\alpha}$ via the refined Gysin map:
\[
i_{p}^{!} : A_{*}(\mathcal{M}^{\cl}_{\alpha}(W)) \to A_{*-3}(\mathcal{C}_{\alpha}), \qquad [\mathcal{C}_{\alpha}]^{\vir} = i_{p}^{!} [\mathcal{M}^{\cl}_{\alpha}(W)]^{\vir}.
\]
Since $c_{1}(W) \cdot h = 2$ and $c_{1}(W) \cdot \alpha = 0$, the standard formula for virtual dimension gives
\[
\vdim_{\CC} \mathcal{M}^{\cl}_{\alpha}(W) = 3, \qquad \quad [\mathcal{C}_{\alpha}]^{\vir} \in A_{0}(\mathcal{C}_{\alpha})_{\QQ}.
\]
Therefore, $\mathcal{C}_{\alpha}$ is proper and has virtual dimension zero. 

We regard the following result \cite[Theorem~6.12]{CCLT} as the open--closed Gromov--Witten correspondence for $(V,L)$ and $W$: 

\begin{thm}[Open--Closed Correspondence]\label{thm: CCLT open/closed thm}
For every compact effective class $\alpha \in H_{2}(V, \ZZ)$ viewed as a class in $H_{2}(W, \ZZ)$, we have
\[
n_{b_{0} + \alpha} = \int_{[\mathcal{C}_{\alpha}]^{\vir}} 1 
\]
where $n_{b_{0}+\alpha}$ are the open Gromov--Witten invariants of $(V, L)$ given in Definition \ref{defn: Open GW KL Defn}.
\end{thm}

We note that on the open side of the correspondence, \cite[Definition 6.9]{CCLT} imposes a similar point-incidence condition on the Kuranishi moduli space via $\ev_{L}$. Its constrained virtual degree coincides with the integral of $\ev_{L}^{*}[\pt]$ arising in our setup in Definition \ref{defn: Open GW KL Defn}.

\subsection{The Virtual Class Theorem}

Let $\sigma = B_{0} \times_{\PP^{1}} B_{0}$ be the zero section of $\pi : X_{\Ban} \to \PP^{1}$. For a fixed $\bm{d}  \in \ZZ_{\geq 0}^{3}$, we streamline the notation and write 
\[
M : = \overline{\mathcal{M}}_{0}(X_{\Ban}, [\sigma] + \beta_{\bm{d}})
\]
for the Deligne--Mumford moduli stack of genus-zero stable maps to $X_{\Ban}$ representing the class
\[
[\sigma] + \beta_{\bm{d}} = [\sigma] + d_{1}[C_{1}] + d_{2}[C_{2}] + d_{3}[C_{3}].
\]
Every stable map in $M$ has one horizontal component, and vertical trees of rational curves mapping to the singular fibers. Projecting the horizontal component to the two factors of $S \times_{\PP^{1}}S$ gives sections $B_{\lambda_{1}}$ and $B_{\lambda_{2}}$, respectively. By the push-pull formula, for every $\mu \in \Lambda :=E_{8}(-1)$
\[
\langle \lambda_{i}, \mu \rangle = (\pi_{i}^{*} \mu) \cdot ([\sigma] + \beta_{\bm{d}}) =0.
\]
Therefore, by non-degeneracy we have $\lambda_{1} = \lambda_{2} =0$, which implies that the image of the horizontal component is $\sigma$. 

Again for fixed $\beta_{\bm{d}}$, using the incidence stacks $\mathcal{C}_{\alpha}$ from the CCLT construction above, we also define
\[
P := \bigsqcup_{\sum_{j}\pr(\alpha_{j})=\beta_{\bm{d}}} \, \prod_{j=1}^{12} \mathcal{C}_{\alpha_{j}} 
\]
The above union is over tuples for which $\mathcal{C}_{\alpha_{j}}$ is non-empty. We allow $\alpha_{j}=0$, which corresponds to a toric cap with no rational trees, and $\mathcal{C}_{0} \cong \text{Spec}(\CC)$. The projected classes to $X_{\Ban}$ have non-negative banana coordinates, so there are only finitely many decompositions of $\beta_{\bm{d}}$ into twelve such classes. Lemma \ref{lemma: toric exhaustion} guarantees a single sufficiently large $V$ (which in turn determines $W$) with only finitely many tuples realized. Therefore, $P$ is a finite disjoint union of proper Deligne--Mumford stacks. 

Note that an object in $P$ is an ordered list of twelve point-constrained stable maps to $W$, as above. Each stable map in this list has a unique component mapping isomorphically to $H \cong \PP^{1}$, and similarly in $M$, each object has a unique horizontal component mapping to $\sigma \cong \PP^{1}$.

\begin{thm}\label{thm: Crucial Virtual Class Theorem}
    There is an algebraic isomorphism of stacks $\Psi: M \to P$ identifying the intrinsic normal cone embeddings for the standard obstruction theories. Consequently, we have the following virtual class identity in the rational Chow group $A_{0}(P)_{\QQ}$
    \[
    \Psi_{*} [M]^{\vir} = \sum_{\sum_{j}\pr(\alpha_{j})=\beta_{\bm{d}}} \boxtimes_{j=1}^{12} [\mathcal{C}_{\alpha_{j}}]^{\vir}.
    \]
    In particular, by Theorem \ref{thm: CCLT open/closed thm} the global Gromov--Witten invariants of $X_{\Ban}$ are related to the open Gromov--Witten invariants of $(V,L)$ by
    \[
    \GW_{0,[\sigma]+\beta_{\bm{d}}}(X_{\Ban}) = \sum_{\sum_{j}\pr(\alpha_{j})=\beta_{\bm{d}}} \prod_{j=1}^{12} n_{b_{0} + \alpha_{j}}.
    \]
    This then establishes Theorem \ref{thm: A-KL GW theorem in main body} by a simple computation. 
\end{thm}

\noindent Our goal for the remainder of this section is to prove Theorem \ref{thm: Crucial Virtual Class Theorem}.

\subsection{Constructing $\Psi$ for Analytic Families}\label{sect: constructing Psi for analytic families}

There are two distinct projective lines at play that we, a priori, need to distinguish carefully:
\begin{enumerate}[(a)]
    \item The zero section $\sigma$, which $\pi : X_{\Ban} \to \PP^{1}$ maps isomorphically onto the base of the Abelian surface fibration
    \item The toric cap $H \subset W$, and we recall that all constrained stable maps of CCLT have a unique component mapping isomorphically to $H$. Moreover, the height function induces an isomorphism
    \[
    w|_{H} : H \xrightarrow{\sim} \PP_{w}^{1}.
    \]
\end{enumerate}
An important ingredient in constructing $\Psi$ analytically is using carefully chosen local coordinates to transport data between the above two projective lines. 

Let $r_{1}, \ldots, r_{12} \in \PP^{1}$ denote the locations of the twelve singular fibers of $\pi$. Recall that in Lemma \ref{lemma: local analytic model} we constructed a local analytic model of a neighbourhood of a singular fiber of $\pi$ defined over an open disk $D_{j}$ centered at $r_{j}$ with local coordinate $w_{j}$. Shrinking the disks if necessary, assume they are all disjoint. Consider also closed disks $K_{j} \subset D_{j}$, and define
\[
U = \PP^{1} \setminus \cup_{j}K_{j}, \qquad \quad A_{j} = U \cap D_{j}.
\]
Each overlap $A_{j}$ is an open annulus surrounding $r_{j}$, and we refer to $U$ as the \emph{open exterior} of the base of the banana manifold. The height coordinate identifies $D_{j}$ with a disk in $H$ via the map
\[
\kappa_{j} = (w|_{H})^{-1} \circ w_{j}.
\]
We denote by $E_{j} = H \setminus \kappa_{j}(K_{j})$ the portion of the toric cap exterior to the image of the closed disk, and we identify the overlaps $E_{j} \cap \kappa_{j}(D_{j})$ isomorphically with the annuli $A_{j}$ via $\kappa_{j}$. Recall also our choice of the incidence point $p=(1,1,a^{*})$ with $a^{*} \in \CC^{*} \subset H$ chosen outside the image of all disks $D_{j}$ under $\kappa_{j}$. For notational ease, we will also write $D_{j}$ and $A_{j}$ for the images $\kappa_{j}(D_{j})$ and $\kappa_{j}(A_{j})$. Over a base $T$, the two copies of $A_{j}$ are identified via $\kappa_{j} \times \text{id}_{T}$. 

We will first construct $\Psi$ as an isomorphism of analytic stacks. This requires that we work over (generally non-reduced) Stein analytic parameter spaces $T$. Define
\[
N := N_{\sigma/X_{\Ban}} \cong \OO_{\PP^{1}}(-1)^{\oplus 2}.
\]
For a coherent $\OO_{T}$-module $J$, we consider $N \boxtimes J$ as a sheaf on $\PP^{1} \times T$ where
\[
N \boxtimes J = \pr^{*}_{\PP^{1}}N \otimes \pr_{T}^{*} J.
\]

In this section we will frequently make use of the following lemma:
\begin{lemma}\label{lemma: technical Cech lemma}
    For all coherent $\OO_{T}$-modules $J$, we get an isomorphism 
    \[
    \Gamma(U \times T, N \boxtimes J) \oplus \bigoplus _{j=1}^{12} \Gamma(D_{j} \times T, N \boxtimes J) \xrightarrow{\;\;\;\sim \;\;\;} \bigoplus_{j=1}^{12}\Gamma(A_{j} \times T, N \boxtimes J) 
    \]
    defined by $(e, (s_{j})) \mapsto (e|_{A_{j}} - s_{j}|_{A_{j}})$. For each $j$, the toric cap analogue is the isomorphism
    \[
    \Gamma(E_{j} \times T, \OO_{H}(-a_{*})^{\oplus 2} \boxtimes J) \oplus  \Gamma(D_{j} \times T, \OO^{\oplus 2} \boxtimes J) \xrightarrow{\;\;\;\sim \;\;\;} \Gamma(A_{j} \times T, \OO^{\oplus 2} \boxtimes J) 
    \]
    defined by $(e_{j}, s_{j}) \mapsto e_{j}|_{A_{j}} - s_{j}|_{A_{j}}$ and satisfying $e_{j}(a^{*}, t) =0$. 
\end{lemma}
\begin{proof}
    In both cases, these are the \v{C}ech difference maps for the respective Stein open covers. Their kernels and cokernels are isomorphic to $H^{0}$ and $H^{1}$ of $\OO_{\PP^{1}}(-1)^{\oplus 2}$ tensored with $J$, and therefore, both vanish over the Stein base $T$. 
\end{proof}

Consider the following family of stable maps into $X_{\Ban}$ parameterized by $T$:
\[
(C, f : C \to X_{\Ban}) \in M(T).
\]
We denote the source family by $q : C \to T$ and define a contraction morphism
\[
c=(\pi \circ f, q): C \to \PP^{1} \times T.
\]
Each geometric fiber $C_{t}$ consists of a unique horizontal component which $f_{t}$ maps isomorphically to $\sigma$ and $c_{t}$ maps isomorphically to $\PP^{1}$. In addition, $C_{t}$ has rational trees which $f_{t}$ map into the singular fiber and $c_{t}$ contracts to the corresponding $r_{j}$. We define for each $j$ the open subset of the source curve 
\[
C_{j} = c^{-1}(D_{j} \times T)
\]
which consists of a horizontal disk attached in a node to a (possibly empty) rational tree which maps to the $j$-th singular fiber.

\begin{lemma}\label{lemma: unique rooted lift}
There is a unique lift $\widetilde{f}_{j} : C_{j} \to W$ of $f|_{C_{j}}$ through the covering map $\rho_{j}$ constructed in Lemma \ref{lemma: local analytic model} whose restriction to the reduced annulus $A_{j} \times T_{\red}$ is the chosen lift of the zero section $(b,t) \mapsto (1,1,w_{j}(b))$.  
\end{lemma}

\begin{proof}
    Pulling back $\rho_j$ along $f|_{C_j}$ gives a $\Gamma$-torsor on $C_j$, where $\Gamma = \Gamma_{\Deck}=\mathbf{Z}^2$, with the prescribed trivialization over $A_j\times T$. Let
    \[
    \nu_j:=c|_{C_j}:C_j\longrightarrow D_j\times T.
    \]
    This morphism is proper, and every fiber over a point is a point or a connected tree of rational curves. Writing $\underline{\Gamma}_{Y}$ for the constant sheaf on an analytic space $Y$, proper topological base change gives
    \[
    (\nu_j)_*\underline{\Gamma}_{C_j}
    \cong \underline{\Gamma}_{D_j\times T},
    \qquad
    R^1(\nu_j)_*\underline{\Gamma}_{C_j}=0
    \]
    and by the Leray spectral sequence, pullback induces the isomorphism
    \[
    \nu_j^*:H^1(D_j\times T,\Gamma)
    \xrightarrow{\sim}H^1(C_j,\Gamma).
    \]
    Here cohomology is taken in the analytic topology with
    constant coefficients. Choose a base point $b\in A_j$. Since $D_j$ is contractible, restriction to $\{b\}\times T$ identifies $H^1(D_j\times T,\Gamma)$ with $H^1(T,\Gamma)$. Together with the above isomorphism, this shows that restriction to the corresponding section $T\to C_j$ is an isomorphism in degree one. The prescribed annular trivialization makes the torsor class vanish on this section, hence globally.

    A global section can therefore be chosen to agree with the zero section $(1,1,w_{j})$. The necessary adjustment is a locally-constant deck transformation on $A_j\times T$, which is pulled back from $T$ because $A_j$ is connected. Any two such global sections differ by a locally constant $\Gamma$-valued function on $C_j$, which also pulls back from $T$. Therefore, there is a unique such lift restricting correctly to $(1,1,w_{j})$. It defines a holomorphic lift because the covering is locally an analytic isomorphism. The same local description, or equivalently formal étaleness, gives the unique extension through nilpotent thickenings. Uniqueness also gives compatibility with analytic base change and source isomorphisms.

\end{proof}

\begin{prop}\label{prop: Main Analytic Isom}
    Given a stable map to $X_{\Ban}$ in class $\sigma + \beta_{\bm{d}}$, excising the rational trees over a disk in the source curve and gluing to each the exterior of the toric cap, produces an ordered tuple of twelve CCLT point-constrained stable maps to $W$. This induces an analytic isomorphism of stacks $\Psi^{\an}: M^{\an} \to P^{\an}$. 
\end{prop}

\begin{proof}
    The approach of the proof will be to give the forward construction explicitly as well as an inverse construction, all valid over arbitrary Stein parameter spaces $T$ with nilradical $I_{T} = \ker(\OO_{T} \to \OO_{T_{\red}})$. Consider a family of stable maps to $X_{\Ban}$ parameterized by $T$
    \[
    (C, f : C \to X_{\Ban}) \in M(T)
    \]
    with source curve $q : C \to T$ and contraction morphism $c$ defined just above. Recall for each $j$ we also defined the open subset $C_{j} = c^{-1}(D_{j} \times T)$ of the source curve. 

    We want to use the data above to construct an element of $P(T)$. By Lemma \ref{lemma: unique rooted lift}, there is a unique lift of $f|_{C_{j}}$, which over the annulus $A_{j}$ we can write in coordinates as
    \[
    \widetilde{f}_{j}(w, t) = \big( \zeta_{1}(w,t), \zeta_{2}(w,t), w) \in (\CC^{*})^{2} \times \PP^{1}_{w}
    \]
    using $w=w_{j}(b)$ for a choice of base point $b \in A_{j}$. Since the zero section corresponds to $(1,1,w)$ we know that we must have $\zeta_{i} = 1+u_{i}$, where $u_{i} \in I_{T} \OO_{A_{j}\times T}$. Consequently, over the annulus, $\log \zeta_{i}$ is well-defined with no convergence or analytic continuation required, since the power series expansion is locally finite. We therefore define
    \[
    z^{f}_{j} = (\log \zeta_{1}, \log \zeta_{2})
    \]
    and invoke Lemma \ref{lemma: technical Cech lemma} with $J=I_{T}$ to obtain unique sections:
    \[
    e_{j} \in \Gamma(E_{j} \times T, \OO_{H}(-a_{*})^{\oplus 2} \boxtimes I_{T}), \qquad s_{j} \in \Gamma(D_{j} \times T, \OO_{H}^{\oplus 2} \boxtimes I_{T})
    \]
    satisfying $z_{j}^{f}|_{A_{j}\times T} = e_{j}|_{A_{j}\times T} - s_{j}|_{A_{j}\times T}$ and $e_{j}(a_{*},t)=0$.
    
    For a pair $s$ of holomorphic functions on $D_{j} \times T$, we let $\Phi_{s}$ denote the torus action with parameter $\exp(s)$ on each height fiber of $W_{j} \times T$, where $W_{j} := W \cap \mathcal{Y}_{j}$. More explicitly, if $w(y) = w_{j}(b)$, then we set
    \[
    \Phi_{s}(y,t) = \big( \exp(s(b,t)) \cdot y, t).
    \]
    This action commutes with the height function, extends to the toric boundary, and has inverse $\Phi_{-s}$. We can glue $C_{j}$ to $E_{j}\times T$ along $A_{j} \times T$ to form the projective curve $C_{j}^{\capp}$ with projection $q_{j}$ to $T$ together with a map $x_{j} : T \to C_{j}^{\capp}$ defined by $x_{j}(t) = (a_{*}, t)$. We now define a CCLT point-constrained stable map $g_{j}: C_{j}^{\capp} \to W$ by specifying it on the two open sets:
    \[
    g_{j}|_{C_{j}} = \Phi_{s_{j}} \circ \widetilde{f}_{j}, \qquad g_{j}|_{E_{j} \times T} = (\exp e_{j,1}(w), \exp e_{j,2}(w), w)
    \]
    This is well-defined on the overlap because $z_{j}^{f}|_{A_{j}\times T} = e_{j}|_{A_{j}\times T} - s_{j}|_{A_{j}\times T}$. Moreover, the condition $e_{j}(a_{*},t)=0$ implies that $g_{j}(x_{j})=p$. We therefore have defined $\Psi$ on an analytic family
    \begin{equation}\label{eqn: Forward construction of Psi}
    \Psi_{T}(C, f) = \big( (C^{\capp}_{j}, x_{j}, g_{j}) \big)_{j=1}^{12} \in P(T).
    \end{equation}
    
    Next, we will describe the inverse construction. Given families of CCLT point-constrained stable maps $(C^{\capp}_{j}, x_{j}, g_{j})$ over $T$ with source projections $q_{j}: C_{j}^{\capp} \to T$, define
    \[
    b_{j} = \big( (w|_{H})^{-1} \circ w \circ g_{j}, q_{j}\big): C_{j}^{\capp} \to H \times T, \qquad C_{j}= b_{j}^{-1}(D_{j} \times T).
    \]
    The restriction of $b_{j}$ to the toric cap exterior is an isomorphism by the same argument used for $c$. Moreover, the image of $g_{j}$ restricted to $C_{j}$ lies in $W_{j}$. Over $A_{j} \times T$, let $z_{j}^{g}$ be the nilpotent torus logarithm of $g_{j}$, which in the disk frame, is a section of $N \boxtimes I_{T}$ over the annulus. Applying the first isomorphism of Lemma \ref{lemma: technical Cech lemma}, we get unique sections 
    \[
    e \in \Gamma(U \times T, N \boxtimes I_{T}), \qquad u_{j} \in \Gamma(D_{j} \times T, N \boxtimes I_{T})
    \]
    satisfying $z_{j}^{g}|_{A_{j} \times T} = e|_{A_{j} \times T} - u_{j}|_{A_{j} \times T}$. On $C_{j}$ we first translate by $\Phi_{u_{j}}$ and then project via $\rho_{j}$, while on the exterior $U \times T$ we apply the section $\exp_{G}(e)$ of $G=X|_{U}$ with identity $\sigma$. On each overlap the translated logarithm is $(z_{j}^{g} + u_{j})|_{A_{j} \times T}$, which by construction agrees with $e|_{A_{j} \times T}$. Hence, the toric and Abelian exponentials agree after projection, and the tuple of maps glue to a stable map to $X$, where the source curve obtained by gluing the $C_{j}$ to $U \times T$. 

    In both the forward and inverse constructions, the sewn source curves are proper over $T$. Flatness and nodality are local on the source, and hold over both pieces. On geometric fibers the translations are the identity, and the covering is a local isomorphism, so the same components are contracted and stability is preserved. On each toric cap, the marking is the exterior section $t \mapsto (a_{*},t)$, which the stable map takes to $p$. 

    Finally, we want to show that our constructions are in fact inverse. Given $f : C \to X$, let $e_{f}$ denote the exterior logarithm in $G=X|_{U}$. Restricting to each annulus, we have $z_{j}^{f}|_{A_{j} \times T} = e_{f}|_{A_{j} \times T}$. After sewing on the $j$-th cap, the annular logarithm is $(e_{f}+s_{j})|_{A_{j} \times T}$. So the inverse splitting is $(e_{f}, (-s_{j})_{j})$. Conversely, starting with the toric caps whose exterior logarithms are $e_{j}$, the inverse construction with disk corrections $u_{j}$ gives annular logarithms $e_{j} + u_{j}$. The forward splitting therefore recovers $e_{j}$, and uses disk corrections $-u_{j}$. In both directions the disk translations cancel and the original exteriors are restored, recovering the sources, maps, and markings. The rooted lifts and splittings are unique, so these constructions commute with base change and with isomorphisms of families, and they therefore give inverse morphisms of analytic stacks.
\end{proof}

\subsection{Comparing the Obstruction Theories}

Having established that $\Psi^{\an}$ gives an analytic isomorphism between $M^{\an}$ and $P^{\an}$, it remains to show that this map induces the correct relationship between the respective obstruction theory data. The main technical result of this section will be the following: 

\begin{prop}\label{prop: technical obstruction theory proposition II}
    The analytic isomorphism $\Psi^{\an}$ identifies the standard absolute Gromov--Witten obstruction data on $M$ with the product of the Gysin-induced obstruction data on each $\mathcal{C}_{\alpha_{j}}$, including the maps from the intrinsic normal stacks. 
\end{prop}

\begin{proof}
    In order to streamline notation, we set $X=X_{\Ban}$. Let $f: C \to X$ be the universal stable map with $q: C \to M$ the universal source curve. Let $g_{j} : C_{j}^{\capp} \to W$ denote the universal CCLT point-constrained stable map where the index $j$ corresponds to the singular banana fiber over $r_{j}$. For each $j$, we pull back via $\Psi^{\an}$ to $M$, and write $q_{j} : C_{j}^{\capp} \to M$ for the resulting families. The marked point defines a section $x_{j} : M \to C_{j}^{\capp}$ satisfying $g_{j} \circ x_{j} = p$. As we saw in Section \ref{sect: constructing Psi for analytic families}, the $j$-th disk piece of $C$ is identified with the corresponding disk piece of $C_{j}^{\capp}$, and we denote this common open set by $C_{j}$. 

    All tangent and cotangent complexes below are analytic. The virtual tangent complexes are the derived pushforwards by $q$ and $q_{j}$, respectively, of the duals of
    \begin{equation*}
        \begin{split}
            & K_{f} = \text{fib}\big( f^{*}\Omega_{X} \xrightarrow{df} L_{C/M}\big) \\[7pt]
            & K_{g_{j},p} = \text{fib}\big(g_{j}^{*}\Omega_{W}(x_{j}) \xrightarrow{dg_{j} \otimes 1} L_{C_{j}^{\capp}/M}(x_{j})\big)
        \end{split}
    \end{equation*}
    where in the second line, $x_{j}$ also denotes the image of the marked point. The twist in the source term accounts for this marking, and the twist in the target term imposes evaluation at $p$, since restriction to $x_{j}$ is the map
    \[
    g_{j}^{*}T_{W} \to x_{j*}(\OO_{M} \otimes T_{p}W)
    \]
    whose kernel is $g_{j}^{*}T_{W}(-x_{j})$. It therefore follows that $Rq_{j*}K^{\vee}_{g_{j},p}$ is the homotopy fiber of the differential of evaluation at the marking. It is the pullback of the analytified virtual tangent complex of the evaluation fiber over $p$, whose algebraic virtual class is the refined Gysin pullback along $i_{p} : \{p\} \hookrightarrow W$ \cite[Theorem 4.8, Corollary 4.9]{ManolacheVirtualPullbacks}.

    Set $B_{f} = c^{*}N$, where $N=N_{\sigma/X}$, and $B_{j} = b_{j}^{*} \OO_{H}(-a_{*})^{\oplus 2}$, with pullbacks from the first factor understood. The infinitesimal actions are, respectively,
    \[
    \ell_{f} : B_{f} \to f^{*}T_{X}, \qquad \quad \ell_{j} : B_{j} \to g_{j}^{*}T_{W}(-x_{j}), 
    \]
    and are given as follows. On the banana exterior open, we define $\ell_{f}$ to be evaluation of the invariant vector fields of the Abelian surface fibration along $f$. On the open set $C_{j}$, it is the evaluation of the two infinitesimal torus fields along $\widetilde{f}_{j}$, followed by $d \rho_{j}$. These agree on the annulus by Lemma \ref{lemma: local analytic model}. On the toric cap side, we define $\ell_{j}$ by evaluation of the two torus fields along $g_{j}$, with the twist allowed by $b_{j}^{*}\OO_{H}(-a_{*}) = \OO_{C_{j}^{\capp}}(-x_{j})$. 

    By appending the duals of the respective maps $\ell_{f}$ and $\ell_{j}$, we get
    \begin{equation*}
        \begin{split}
        & \widehat{K}_{f} = \text{fib}\big(f^{*} \Omega_{X} \xrightarrow{(df, \ell_{f}^{\vee})} L_{C/M} \oplus B_{f}^{\vee} \big) \\[6pt]
        & \widehat{K}_{g_{j},p} = \text{fib}\big(g_{j}^{*}\Omega_{W}(x_{j}) \xrightarrow{(dg_{j} \otimes 1, \ell_{j}^{\vee})} L_{C_{j}^{\capp}/M}(x_{j}) \oplus B_{j}^{\vee} \big).
        \end{split}
    \end{equation*}
    Both $B_{f}$ and $B_{j}$ restrict to $\OO(-1)^{\oplus 2}$ on the degree-one component and are trivial restricted to rational trees. Normalization and proper base change give $Rq_{*}B_{f} = Rq_{j*}B_{j} =0$ which implies that in both cases, $\widehat{K} \to K$ induces an isomorphism after duality and pushforward.

    On the banana exterior, $d \pi \circ df$ is the identity in the coordinates of the contraction, and $\ell_{f}$ identifies $B_{f}$ with the vertical tangent bundle. Thus, $(df, \ell_{f}^{\vee})$ is an isomorphism on the exterior. On the toric cap exterior, the same arugment holds using the height projection and the two torus directions, with both twisted by $-x_{j}$. It follows that the augmented fibers defined above therefore vanish on the exteriors and annuli. Thus, Mayer--Vietoris implies that we have quasi-isomorphisms
    \begin{equation}\label{eqn: augmented quasi-isoms}
    Rq_{*} \widehat{K}_{f}^{\vee} \simeq \bigoplus_{j=1}^{12} (R q|_{C_{j}})_{*}(\widehat{K}_{f}^{\vee}|_{C_{j}}), \qquad Rq_{j *} \widehat{K}_{g_{j},p}^{\vee} \simeq (R q|_{C_{j}})_{*} (\widehat{K}_{g_{j},p}^{\vee}|_{C_{j}})
    \end{equation}
    On $C_{j}$, we identify the two Lie bundles in their torus frames and denote the common bundle by $B$. Let $s_{j}$ denote the torus Lie algebra-valued section on $D_{j} \times M$ pulled back to 
    $C_{j}$ by the contraction morphism used in the forward construction in the proof of Proposition \ref{prop: Main Analytic Isom}. On $C_{j}$, and using notation from the previous section, we have
    \[
    (g_{j}, q_{j})|_{C_{j}} = \Phi_{s_{j}} \circ (\widetilde{f}_{j}, q|_{C_{j}}).
    \]
    The covering map and the translation morphism $\Phi_{s_{j}}$ give the isomorphism 
    \[
    P_{j} := (d \Phi_{s_{j}} \circ (d \rho_{j})^{-1})^{\vee} : g_{j}^{*} \Omega_{W}|_{C_{j}} \xrightarrow{\sim} f^{*} \Omega_{X}|_{C_{j}}.
    \]
    This isomorphism intertwines the relative differentials and satisfies $\ell_{f}^{\vee} \circ P_{j} = \ell_{j}^{\vee}$, which follows from commutativity of the height-preserving torus action. This identifies the two augmented fibers on $C_{j}$, and therefore by \eqref{eqn: augmented quasi-isoms}, the two global obstruction complexes. 

    It remains to identify the two obstruction morphisms. Set $L=L_{M^{\an}}$. For a universal map $u:Z \to Y$ to a smooth target with source projection $a:Z \to M^{\an}$, the absolute obstruction morphism is adjoint to $\kappa_{u}$ in the sequence below \cite[Appendix C.2]{AbramovichFantechiDegeneration}. Transitivity for the composition
    \[
    Z \xrightarrow{(u,a)}Y \times M^{\an} \to Y
    \]
    gives the transitivity triangle of cotangent complexes, shifted by $[-1]$:
    \begin{equation}\label{eqn: cotangent complex sequence}
    a^{*}L[-1] \to L_{Z/Y}[-1] \to L_{Z/(Y \times M^{\an})}[-1] \xrightarrow{\kappa_{u}} a^{*}L.    
    \end{equation}
    Transitivity for $Z \to Y \to \pt$ and $Z \to Y \times M^{\an} \to M^{\an}$ identifies the two middle terms above with $\text{fib}(u^{*}\Omega_{Y} \to L_{Z})$ and $\text{fib}(u^{*}\Omega_{Y} \to L_{Z/M^{\an}})$, respectively. 
    
    For the toric cap, the map from the pulled-back marked theory to the incidence theory is compatible with the obstruction morphisms. On the source it comes from $g_{j}^{*}\Omega_{W} \hookrightarrow g_{j}^{*}\Omega_{W}(x_{j})$, with logarithmic cotangents along the marking. On $C_{j}$, this inclusion is an isomorphism, and the logarithmic cotangents reduce to ordinary cotangents. Hence, \eqref{eqn: cotangent complex sequence} applies there. On $C_{j}$, we define
    \[
    A_{h} :=\text{fib}\big(h^{*}\Omega_{Y} \xrightarrow{(dh,\ell_{h}^{\vee})} L_{C_{j}}\oplus B^{\vee}\big)
    \]
    for $(h,Y) = (f, X)$ or $(h,Y) = (g_{j}, W)$, in which case we set $\ell_{g_{j}} = \ell_{j}$. Projecting $L_{C_{j}}$ to $L_{C_{j}/M^{\an}}$ gives the augmented relative fiber in \eqref{eqn: augmented quasi-isoms}. Since this projection has fiber $q^{*}L$, the absolute and relative fibers fit into the commutative diagram:
    \begin{equation}\label{eqn: big commutative diagram}
    \begin{tikzcd}[column sep=large, row sep=small]
    q^*L[-1] \arrow[r] \arrow[d,equal]
    & A_{g_j} \arrow[r] \arrow[d,"\sim"']
    & \widehat K_{g_j,p}|_{C_j}
      \arrow[r,"\widehat\kappa_{g_j}"]
      \arrow[d,"\,\, \widehat P_j","\sim"']
    & q^*L \arrow[d,equal]
    \\
    q^*L[-1] \arrow[r]
    & A_f \arrow[r]
    & \widehat K_f|_{C_j}
      \arrow[r,"\widehat\kappa_f"']
    & q^*L.
    \end{tikzcd}
    \end{equation}
    Forgetting $B^{\vee}$ maps both rows in the above diagram to \eqref{eqn: cotangent complex sequence} over $C_{j}$. Thus, $\widehat{\kappa}_{h}$ is the augmented adjoint, and therefore the obstruction morphism. 

    We must explain some ingredients in the diagram \eqref{eqn: big commutative diagram} and establish that it is a morphism of transitivity triangles. Let $i: q^{*}L \to L_{C_{j}}$ be the transitivity map, and let $\eta_{j}:B^{\vee} \to q^{*}L$ be the pullback of $ds_{j}$ over $D_{j}$ along $c|_{C_{j}}$. Recalling that $W_{j} = W \cap \mathcal{Y}_{j}$, in the splitting
    \[
    L_{W_{j} \times M^{\an}} = \pr^{*}_{W_{j}}\Omega_{W_{j}} \oplus \pr^{*}_{M^{\an}}L_{M^{\an}}
    \]
    the moduli-base component of $d\Phi_{s_{j}}$ on target covectors is $\eta_{j} \circ \ell_{j}^{\vee}$. Thus, chain rule gives
    \[
    dg_{j} = df \circ P_{j} + i \circ \eta_{j} \circ \ell_{j}^{\vee}.
    \]
    Together with $\ell_{f}^{\vee} \circ P_{j} = \ell_{j}^{\vee}$, we then have
    \[
    S_j\circ(dg_j,\ell_j^\vee)
    = (df,\ell_f^\vee)\circ P_j,
    \qquad
    S_j =
    \begin{pmatrix}
    1 & -i\eta_j \\
    0 & 1
    \end{pmatrix}.
    \]
    The shear $S_{j}$ fixes $q^{*}L$ and induces the identity on $L_{C_{j}/M^{\an}} \oplus B^{\vee}$. Functoriality of the fibers then establishes \eqref{eqn: big commutative diagram} as a diagram of transitivity triangles, such that the middle vertical maps are the fiber maps induced by $(P_{j}, S_{j})$ and $(P_{j}, \text{id})$, respectively. 

    Let us set $L^{[-1,0]} = \tau_{\geq -1} L$. For either source projection $a$ on the banana or the toric cap, the projection formula gives quasi-isomorphisms
    \[
    \mathrm{R}\mathcal{H}om_{M^{\an}}\big((Ra_{*}\widehat{K}^{\vee})^{\vee},L^{[-1,0]}\big) \simeq Ra_{*} (\widehat{K}^{\vee} \otimes^{L} a^{*}L^{[-1,0]})
    \]

    Let $E_{M}^{\an}$ and $E_{P}^{\an}$ denote the analytic absolute obstruction complexes for the moduli stacks $M$ and $P$, respectively. By the acyclicity of the appended Lie bundles, on $M^{\an}$ we have
    \[
    E_{M}^{\an} \simeq \big(Rq_{*}\widehat{K}_{f}^{\vee}\big)^{\vee}, \qquad (\Psi^{\an})^{*}E_{P}^{\an} \simeq\bigg( \bigoplus_{j=1}^{12} Rq_{j*} \widehat{K}_{g_{j},p}^{\vee}\bigg)^{\vee}
    \]
    together with a commuting square
    \[
    \begin{tikzcd}[column sep=large]
    (\Psi^{\an})^*E_{P}^{\an}
    \arrow[r,"\sim"] \arrow[d]
    &
    E_{M}^{\an} \arrow[d]
    \\
    (\Psi^{\an})^*\tau_{\ge -1}L_{P^{\an}}
    \arrow[r,"d\Psi^{\an}"']
    &
    \tau_{\ge -1}L_{M^{\an}}.
    \end{tikzcd}
    \]
    The isomorphisms $\widehat{P}_{j}$ together with \eqref{eqn: augmented quasi-isoms} induce the top map in the square by duality and pushforward. The projection formula above together with \eqref{eqn: augmented quasi-isoms} identify maps into $L^{[-1,0]}$ with the restriction of their adjoints to the disks. On each $C_{j}$, the diagram of transitivity triangles gives $\widehat{\kappa}_{g_{j}} = \widehat{\kappa}_{f} \circ \widehat{P}_{j}$. Therefore, the obstruction morphisms agree under the top isomorphism once the cotanget targets are identified via $d\Psi^{\an}$. Moreover, the instrinsic normal stack maps and hence, the cone embeddings, agree. 
\end{proof}

\begin{proof}[Proof of Theorem \ref{thm: Crucial Virtual Class Theorem}]
Both moduli stacks $M$ and $P$ are proper, so Theorem C of \cite{HallRelativeGAGA} algebraizes the isomorphism $\Psi^{\an}$ as well as its inverse. Analytification commutes with cotangent complexes and with the proper derived pushforwards along the universal curves, see \cite[Theorem 7.1]{PortaGAGA} and \cite[Corollary 5.25]{PortaYuRepresentability}. By GAGA on the proper stack $M$, the isomorphism of obstruction complexes descends to the algebraic category, together with its compatibility with the maps to the truncated cotangent complexes \cite[Theorem 7.2]{PortaGAGA}. This identifies the algebraic intrinsic normal cone embeddings. Taking zero-section Gysin pullbaks and applying the virtual class product formula \cite{BehrendFantechi} on each summand of $P$, we get:
\[
\Psi_{*}[M]^{\vir} = \sum_{\sum_{j}\pr(\alpha_{j})=\beta_{\bm{d}}} \boxtimes_{j=1}^{12} [\mathcal{C}_{\alpha_{j}}]^{\vir}
\] 
where $\Psi_{*}$ is the proper pushforward in rational Chow groups along the algebraic isomorphism.
\end{proof}

\section{The Kanazawa-Lau Series and Hecke Operators}\label{sec: Kanazawa Lau section}

In the previous section we proved that the Kanazawa--Lau series $\Delta_{\KL}$ (Definition \ref{defn: KL generating series defn}) is related to the Gromov--Witten theory of the banana manifold through the formula
\[
A_{0, \sigma}(\Omega) = (qQ)^{-\frac{1}{2}} \Delta_{\KL}(\Omega)^{12}.
\]
By Theorem \ref{thm: Factorization Theorem}, in order to complete the proof of Theorem \ref{thm: Main F_0,1 Theorem Intro} we must show that $\Delta_{\KL}$ can be expressed as an infinite product using the action of Hecke operators on quasi-Jacobi forms. In particular, the main goal of this section is to prove:
\begin{thm}\label{thm: KL Theorem in Main Body}
   Let $P(\tau) = \prod_{n=1}^{\infty}(1-q^{n})^{-1}$, and let $\varphi(\tau,z)$ be the weight-zero index-one quasi-Jacobi form defined in \eqref{eqn: main QJac in intro} with Fourier coefficients $c(n,\ell)$. Then
   \[
   \log \Delta_{KL} = \log P(\tau) + \frac{1}{12}\sum_{m=1}^{\infty}Q^{m}(V_{m}\varphi)(\tau, z)
   \]
   where $V_{m}$ is the weight-zero index-$m$ Hecke operator. It then follows that
   \[
    \Delta_{\KL}(\Omega) = \prod_{\substack{ (m,n) \neq (0,0) \\ \ell \in \ZZ}}\big(1-Q^{m}q^{n}y^{\ell}\big)^{-\frac{1}{12}c(nm,\ell)}.
    \]
    where it is understood that the indices $m,n$ range over non-negative integers. 
\end{thm}

\subsection{The Logarithmic Expansion}

For each $j \geq 2$, let us define the set
\[
\mathcal{C}_{j} = \big\{ (\ell_{1}, \ldots, \ell_{j}) \in \big(\ZZ^{2} \setminus\{(0,0)\}\big)^{j} \, : \, \ell_{1} + \cdots + \ell_{j} = (0,0) \big \}.
\]
Kanazawa--Lau \cite[Theorem 5.6]{KanazawaLau} give the following explicit formula 
\begin{equation}\label{eqn: KL's definition of logDeltaKL}
\log \Delta_{\KL}(\Omega) = \sum_{j=2}^{\infty} \frac{(-1)^{j}}{j} \sum_{(\ell_{1}, \ldots, \ell_{j}) \in \mathcal{C}_{j}} Q^{\frac{1}{2}\sum b_{i}^{2}} q^{\frac{1}{2}\sum a_{i}^{2}} y^{\sum a_{i} b_{i}} \in \QQ[y, y^{-1}]\llbracket Q,q \rrbracket
\end{equation}
where we write $\ell_{i} = (a_{i}, b_{i})$, and where the sums in the exponents of the variables are understood to be over the range $i=1,\ldots, j$. We first note that the balancing condition defining $\mathcal{C}_{j}$ immediately implies that no fractional powers of $Q$ or $q$ appear in this formula. Moreover, $\log \Delta_{\KL}$ is clearly symmetric under the exchange of $Q$ and $q$. Consider the formal series
\[
\mathcal{T}(\Omega; x,t) = 1 + \!\!\!\!\! \sum_{\substack{ (a,b) \in \ZZ^{2} \\ (a,b) \neq (0,0)}} Q^{\frac{b^{2}}{2}} q^{\frac{a^{2}}{2}} y^{ab}x^{a}t^{b} \in \QQ[y^{\pm1}, x^{\pm 1}, t^{\pm 1}] \llbracket Q^{\frac{1}{2}}, q^{\frac{1}{2}} \rrbracket .
\]
Because the constant term is $1$, the logarithm of $\mathcal{T}$ is well defined as a formal power series in $Q^{\frac{1}{2}}$ and $q^{\frac{1}{2}}$. We immediately get the following from standard properties of the logarithm:
\begin{lemma}\label{lemma: log Delta_KL and constant term}
    We have an equality of formal power series in $\QQ[y, y^{-1}]\llbracket Q, q \rrbracket$,
    \[
    \log \Delta_{\KL}(\Omega) = -\Coef_{x^{0}t^{0}} \big(\log \mathcal{T}(\Omega; x, t)\big),
    \]
    where $\Coef_{x^{0}t^{0}}$ denotes the Laurent coefficient of $x^{0}t^{0}$. 
\end{lemma}

We define the following normalized reciprocal of the Dedekind eta function
\[
P(\tau) = q^{\frac{1}{24}} \eta(\tau)^{-1} = \prod_{n=1}^{\infty}(1-q^{n})^{-1}.
\]

\begin{prop}\label{prop: Fourier-Jacobi expansion of Kanazawa-Lau}
    For all integers $m \geq 1$ and $j \geq 2$, let $\mathcal{B}_{j,m}$ be the finite set of ordered tuples $\bm{b} = (b_{1}, \ldots, b_{j})$ consisting of non-vanishing integers satisfying $\sum_{i=1}^{j}b_{i} =0$ and $\sum_{i=1}^{j}b_{i}^{2} = 2m$. We then have the following equality of formal power series
    \[
    \log \Delta_{\KL}(\Omega) = \log P(\tau) + \sum_{m=1}^{\infty} Q^{m} L_{m}(\tau, z)
    \]
    where, writing $x = e^{2 \pi i v}$, we define
    \[
    L_{m}(\tau, z) := \sum_{j=2}^{2m} \frac{(-1)^{j}}{j} \sum_{\bm{b} \in \mathcal{B}_{j,m}} \Coef_{x^{0}} \bigg( \prod_{i=1}^{j} \frac{\vartheta_{3}(\tau, v+b_{i}z)}{\vartheta_{3}(\tau,v)} \bigg).
    \]
    Note that explicit formulas for all Jacobi theta functions $\vartheta_{i}(\tau, z)$ appear in Appendix \ref{appendix: vanishing theorem}. 
\end{prop}

\begin{proof}
    Let us begin by considering $\mathcal{T}(\Omega; x, t)$ and separating the terms with $b=0$:
    \[
    \mathcal{T}(\Omega; x, t) = \vartheta_{3}(\tau,v) \big(1 + \mathcal{U}(\Omega; x,t)\big), \qquad \mathcal{U}(\Omega; x, t) = \sum_{b \neq 0} Q^{\frac{b^{2}}{2}}t^{b}\frac{\vartheta_{3}(\tau,v+bz)}{\vartheta_{3}(\tau,v)}.
    \]
    By Lemma \ref{lemma: log Delta_KL and constant term}, we then have that
    \[
    \log \Delta_{\KL}(\Omega) = -\Coef_{x^{0}}\log \vartheta_{3}(\tau,v)+ \Coef_{x^{0}t^{0}} \sum_{j=1}^{\infty}\frac{(-1)^{j}}{j} \mathcal{U}(\Omega; x,t)^{j}.
    \]
    We first analyze the second term. Note that the terms in $\mathcal{U}^{j}$ are indexed by ordered tuples $(b_{1}, \ldots, b_{j})$ of non-vanishing integers, and such a tuple contributes to a term $Q^{m}t^{0}$ if and only if
    \[
    \sum_{i=1}^{j} b_{i} =0, \qquad \sum_{i=1}^{j} b_{i}^{2} = 2m.
    \]
    The first condition rules out $j=1$ and implies that $\sum_{i} b_{i}^{2}$ is even. Since each $b_{i}$ is non-zero, the second condition implies that $j \leq 2m$. Hence, the second term equals $L_{m}(\tau, z)$. 
    
    All that remains is to analyze $\Coef_{x^{0}}\log \vartheta_{3}(\tau,v)$. By the Jacobi triple product
    \[
    \vartheta_{3}(\tau,v) = \prod_{n=1}^{\infty}(1-q^{n})(1+xq^{n-\frac{1}{2}})(1+x^{-1}q^{n-\frac{1}{2}}),
    \]
    the last two factors contribute strictly positive or negative powers of $x$ to $\log \vartheta_{3}(\tau, v)$. Consequently, we have
    \[
    -\Coef_{x^{0}} \log \vartheta_{3}(\tau, v) = - \sum_{n=1}^{\infty}\log(1-q^{n}) = \log P(\tau)
    \]
    which completes the proof. 
\end{proof}

\subsection{Quasi-Jacobi Structure}

We now turn to showing that the quantities $L_{m}(\tau, z)$ defined in Proposition \ref{prop: Fourier-Jacobi expansion of Kanazawa-Lau} are quasi-Jacobi forms of a certain type. Let $J^{\weak}_{k,m}$ denote the space of weak Jacobi forms of weight $k$ and index $m$ (see Appendix \ref{appendix: vanishing theorem}). We define the following functions
\begin{equation*}
\begin{split}
& \mathcal{R}_{m}(\tau, z, u) = \sum_{j=2}^{2m} \frac{(-1)^{j}}{j} \sum_{\bm{b} \in \mathcal{B}_{j,m}}  \bigg( \prod_{i=1}^{j} \frac{\vartheta_{1}(\tau, u + b_{i}z)}{\vartheta_{1}(\tau,u)} \bigg), \\[6pt]
&\mathcal{L}_{m}(\tau, z, v) = \sum_{j=2}^{2m} \frac{(-1)^{j}}{j} \sum_{\bm{b} \in \mathcal{B}_{j,m}}  \bigg( \prod_{i=1}^{j} \frac{\vartheta_{3}(\tau, v+b_{i}z)}{\vartheta_{3}(\tau,v)} \bigg)
\end{split}
\end{equation*}
where $\mathcal{B}_{j,m}$ is defined in Proposition \ref{prop: Fourier-Jacobi expansion of Kanazawa-Lau}. Setting $x=e^{2 \pi i v}$, we note
\[
L_{m}(\tau, z) = \Coef_{x^{0}} \mathcal{L}_{m}(\tau, z, v).
\]
From the standard transformation laws of $\vartheta_{1}$, we observe that 
\[
\mathcal{R}_{m}(\tau, z, u+1) = \mathcal{R}_{m}(\tau, z, u), \qquad \mathcal{R}_{m}(\tau, z, u+\tau) = \mathcal{R}_{m}(\tau, z, u)
\]
where the second symmetry follows from $\sum_{i}b_{i} =0$. Moreover, because $\vartheta_{1}$ has simple zeros when $u$ coincides with a lattice point in $\Lambda_{\tau} = \ZZ \oplus \tau \ZZ$, all possible poles (in $u$) of $\mathcal{R}_{m}$ lie in $\Lambda_{\tau}$.

\begin{lemma}\label{lemma: laurent coefficients are weak Jacobi}
    For all $m \geq 1$, the function $\mathcal{R}_{m}$ admits a Laurent expansion about $u=0$ of the form
    \[
    \mathcal{R}_{m}(\tau, z, u) = \sum_{j=-2m}^{\infty}r_{j}(\tau,z)u^{j}.
    \]
    Moreover, $r_{-2k}(\tau, z) \in J^{\weak}_{-2k, m}$ for all $k=0, \ldots, m$.  
\end{lemma}

\begin{proof}
    In the definition of $\mathcal{R}_{m}$, since $\vartheta_{1}(\tau, u)$ has a simple zero at $u=0$, a summand indexed by a tuple of length $j$ has a pole of order at most $j \leq 2m$. Hence, $\mathcal{R}_{m}$ admits a Laurent expansion about $u=0$ of the form above. From a straightforward computation using the classical modular transformation law of $\vartheta_{1}$ together with the defining conditions of $\mathcal{B}_{j,m}$, we know that $\mathcal{R}_{m}$ satisfies
    \[
    \mathcal{R}_{m} \bigg(\frac{a \tau + b}{c \tau+d}, \frac{z}{c\tau+d}, \frac{u}{c\tau+d}\bigg) = \exp\bigg(\frac{2 \pi i m c z^{2}}{c \tau +d}\bigg) \mathcal{R}_{m}(\tau, z, u), \qquad \begin{pmatrix}
a & b \\
c & d
\end{pmatrix} \in \text{SL}_{2}(\ZZ).
    \]
    Substituting the Laurent expansion on both sides we see
    \[
    r_{-2k}\bigg(\frac{a \tau + b}{c \tau+d}, \frac{z}{c \tau +d}\bigg) = (c\tau+d)^{-2k}\exp\bigg(\frac{2 \pi i m c z^{2}}{c \tau +d}\bigg) r_{-2k}(\tau, z),
    \]
    which is exactly the modular transformation law for weight $-2k$ and index $m$. The elliptic transformation law for $\vartheta_{1}$ is
    \[
    \vartheta_{1}(\tau, v + \ell\tau + n) = (-1)^{\ell +n} q^{-\frac{\ell^{2}}{2}}e^{- 2 \pi i \ell v} \vartheta_{1}(\tau, v).
    \]
    Using this together with the defining conditions of $\sum_{i} b_{i} = 0$ and $\sum_{i}b_{i}^{2} = 2m$ in the definition of $\mathcal{R}_{m}$, we see that the Laurent coefficients satisfy, for all $\lambda, \mu \in \ZZ$,
    \[
    r_{-2k}(\tau, z + \lambda \tau + \mu) = q^{-m \lambda^{2}}y^{-2 m \lambda} r_{-2k}(\tau, z)
    \]
    which is the elliptic transformation law of a Jacobi form of index $m$. 

    It remains to verify the weak condition at the cusp $q=0$. If we define the normalized theta function
    \[
    \vartheta^{\circ}_{1}(q, u) := q^{-\frac{1}{8}}\vartheta_{1}(\tau, u) = -i \sum_{a \in \ZZ} (-1)^{a} q^{\frac{1}{2}a(a+1)}e^{2 \pi i u (a+\frac{1}{2})}
    \]
    we observe that only non-negative integer powers of $q$ arise. Moreover, at $q=0$ we have
    \[
    \vartheta^{\circ}_{1}(0,u) = 2\sin(\pi u).
    \]
    Therefore, if we define $\vartheta^{\circ}_{1}(q, u) = uH(q,u)$, then we see that $H$ is holomorphic in a neighbourhood of $(q,u) = (0,0)$ and that $H(0,0) = 2 \pi$. The product of ratios of theta functions in the definition of $\mathcal{R}_{m}$ can be written as
    \[
    \prod_{i=1}^{j} \frac{\vartheta_{1}(\tau, u + b_{i}z)}{\vartheta_{1}(\tau,u)} = \frac{u^{-j}}{H(q,u)^{j}} \prod_{i=1}^{j}\vartheta^{\circ}_{1}(q, u+b_{i}z).
    \]
    Since $H^{-j}$ is holomorphic and non-zero at $(0,0)$, its Taylor expansion contains only non-negative integer powers of $q$ and $u$. Finally, for each degree in $q$, the product over $\vartheta^{\circ}_{1}(q, u+b_{i}z)$ receives contributions from finitely many tuples $(a_{1}, \ldots, a_{j})$, resulting in terms
    \[
    y^{\sum_{i}b_{i}(a_{i}+\frac{1}{2})} = y^{\sum_{i}a_{i}b_{i}}
    \]
    using $\sum_{i}b_{i}=0$. Therefore, only integral powers of $y$ arise, which shows that $r_{-2k}$ has the Fourier expansion of a weak Jacobi form. 
\end{proof}

\subsection{A Residue Formula}

The standard definition of the normalized Weierstrass zeta function for the lattice $\Lambda_{\tau} = \ZZ \oplus \tau \ZZ$ is  
\[
\zeta(\tau, u) = \frac{1}{u} + \sum_{\lambda \in \Lambda_{\tau} \setminus 0} \bigg( \frac{1}{u-\lambda} + \frac{1}{\lambda} + \frac{u}{\lambda^{2}} \bigg),
\]
and we note that the sum converges away from $\Lambda_{\tau}$. If we define the normalized modular Eisenstein series of weight $2k$:
\[
G_{2k}(\tau) = \sum_{ \lambda \in \Lambda_{\tau} \setminus0} \lambda^{-2k}, \qquad (k \geq 2),
\]
then the Laurent expansion of $\zeta$ around $u=0$ is given by
\[
\zeta(\tau, u) = \frac{1}{u} - \sum_{k=2}^{\infty} G_{2k}(\tau) u^{2k-1}.
\]
We then define the quasi-periodic function
\[
Z(\tau, u) = \zeta(\tau, u) -\frac{\pi^{2}}{3}E_{2}(\tau) u
\]
where we note that $E_{2}(\tau)$ is the quasi-modular Eisenstein series of weight two, normalized to have constant term $1$. The poles of $Z$ (in u) again lie in the lattice $\Lambda_{\tau}$, and the quasi-periods are
\[
Z(\tau, u+1) = Z(\tau, u), \qquad Z(\tau, u + \tau) = Z(\tau, u) - 2 \pi i.
\]
Setting $G_{2}(\tau) = \frac{\pi^{2}}{3}E_{2}(\tau)$, we then get the Laurent expansion
\begin{equation}\label{eqn: Laurent exp of Z}
Z(\tau, u) = \frac{1}{u} -\sum_{k=1}^{\infty}G_{2k}(\tau)u^{2k-1}. 
\end{equation}

Let $\mathcal{Q}_{m}$ be the space of weight-zero index-$m$ quasi-Jacobi forms of the form
\[
f(\tau, z) = f_{0}(\tau, z)+E_{2}(\tau)f_{-2}(\tau, z)
\]
for some $f_{0} \in J^{\weak}_{0,m}$ and $f_{-2} \in J^{\weak}_{-2,m}$, see Appendix \ref{appendix: vanishing theorem}. 

\begin{lemma}
    For all $m \geq 1$, we have that $\chi_{m}(\tau, z) \in J^{\weak}_{0,m}$ where
    \[
    \chi_{m}(\tau, z) := \Res_{u=0}(\mathcal{R}_{m} \cdot \zeta \, du).
    \]
    Moreover, recalling the definition of $L_{m}(\tau, z)$ in Proposition \ref{prop: Fourier-Jacobi expansion of Kanazawa-Lau}, we have
   \[
    L_{m}(\tau, z) = \chi_{m}(\tau, z) -\frac{\pi^{2}}{3} E_{2}(\tau)r_{-2}(\tau, z),
    \]
    where $r_{-2} \in J^{\weak}_{-2,m}$ was given in Lemma \ref{lemma: laurent coefficients are weak Jacobi}. Therefore, it follows that $L_{m} \in \mathcal{Q}_{m}$. 
\end{lemma}

    \begin{proof}
    The approach of this proof is to apply the residue theorem and contour integration of quasi-periodic functions in the $u$-plane. Let $p=\frac{1}{2}(1+\tau)$ and consider the oriented parallelogram in the $u$-plane shown in Figure \ref{fig:contours}. Let us denote by
    \[
    \Gamma = \Gamma_{1} + \Gamma_{2} + \Gamma_{3} + \Gamma_{4}
    \]
    the clockwise boundary loop. The only lattice point of $\Lambda_{\tau}$ in the interior of $\Gamma$ is the origin, and the boundary is disjoint from $\Lambda_{\tau}$. 
    
    \begin{figure}[htbp]
    \centering
    \includegraphics[width=0.6 \textwidth]{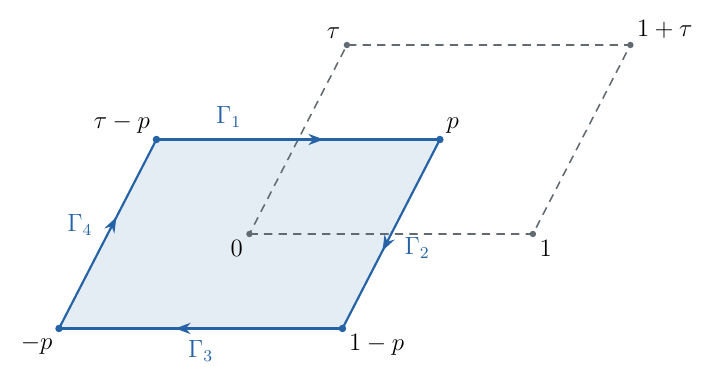}
    \caption{The region (in blue) in the $u$-plane over which we will perform contour integrals.}
    \label{fig:contours}
    \end{figure}
    
    Define the function $\mathcal{F}_{m}(\tau, z, u) := \mathcal{R}_{m}(\tau, z, u)Z(\tau, u)$, which has quasi-periods induced from those of $Z$:
    \[
    \mathcal{F}_{m}(\tau, z, u+1) = \mathcal{F}_{m}(\tau, z, u), \qquad \mathcal{F}_{m}(\tau, z, u-\tau) = \mathcal{F}_{m}(\tau, z, u) + 2 \pi i \mathcal{R}_{m}(\tau, z, u).
    \]
    We want to evaluate the contour integral over the parallelogram $\Gamma$. Since $\mathcal{F}_{m}$ is meromorphic on $\Gamma$ and its interior with the only pole occurring at $u=0$, we know
    \[
    \oint_{\Gamma} \mathcal{F}_{m}(\tau, z, u) du = -2 \pi i \, \text{Res}_{u=0}(\mathcal{F}_{m}du).
    \]
    Here $\text{Res}_{u=0}(\mathcal{F}_{m}du)$ is the coefficient of $u^{-1}$ in the Laurent expansion of $\mathcal{F}_{m}$. We compute this coefficient using the Laurent expansions of $\mathcal{R}_{m}$ in Lemma \ref{lemma: laurent coefficients are weak Jacobi} and $Z$ given in \eqref{eqn: Laurent exp of Z}. This gives:
    \begin{equation*}
        \begin{split}
            -\frac{1}{2 \pi i}\oint_{\Gamma} \mathcal{F}_{m}(\tau, z, u)du & = r_{0}(\tau, z) - \sum_{k=1}^{m} G_{2k}(\tau) r_{-2k}(\tau, z) \\[7pt]
            & = \chi_{m}(\tau, z) - \frac{\pi^{2}}{3}E_{2}(\tau) r_{-2}(\tau, z)
        \end{split}
    \end{equation*}
    where $\chi_{m}(\tau, z) := \Res_{u=0}(\mathcal{R}_{m} \cdot \zeta \, du)$, and is given explicitly by 
    \[
    \chi_{m}(\tau, z) = r_{0}(\tau, z) - \sum_{k=2}^{m} G_{2k}(\tau)r_{-2k}(\tau, z).
    \]
    We conclude from Lemma \ref{lemma: laurent coefficients are weak Jacobi} that $\chi_{m} \in J^{\weak}_{0,m}$ and $r_{-2} \in J^{\weak}_{-2,m}$. 

    Next, we turn to explicitly evaluating the contour integral of $\mathcal{F}_{m}$ over $\Gamma$. By making the substitution $u=v+1$ and using the quasi-periods, we see that the integrals over the two sides cancel:
    \[
    \int_{\Gamma_{2}}\mathcal{F}_{m}(\tau, z, u) du = \int_{-\Gamma_{4}} \mathcal{F}_{m}(\tau, z, v+1)dv = -\int_{\Gamma_{4}} \mathcal{F}_{m}(\tau, z, v) dv .
    \]
    We then integrate over the top and the bottom, noting that it is convenient to substitute $u=v-\tau$ on $\Gamma_{3}$. Again using the quasi-periods of $\mathcal{F}_{m}$ we see
    \begin{equation*}
        \begin{split}
            \int_{\Gamma_{1}+ \Gamma_{3}} \mathcal{F}_{m}(\tau, z, u) du & = \int_{\Gamma_{1}}\mathcal{F}_{m}(\tau, z, v)dv - \int_{\Gamma_{1}}\mathcal{F}_{m}(\tau, z, v-\tau)dv \\[7pt]
            & = -2 \pi i \int_{\Gamma_{1}} \mathcal{R}_{m}(\tau, z, u) du.
        \end{split}
    \end{equation*}
    We will now evaluate the integral of $\mathcal{R}_{m}$ over $\Gamma_{1}$. For $p=\frac{1}{2}(1+\tau)$, note that the theta function transformation 
    \[
    \vartheta_{1}(\tau, u+p) = q^{-\frac{1}{8}}e^{-\pi i u} \vartheta_{3}(\tau, u)
    \]
    implies $\mathcal{R}_{m}(\tau, z, u+p) = \mathcal{L}_{m}(\tau, z, u)$ using that $\sum_{i}b_{i} = 0$. Therefore, recalling that $x=e^{2 \pi i v}$
    \[
    \int_{\Gamma_{1}}\mathcal{R}_{m}(\tau, z, u)du = \int_{-1}^{0} \mathcal{L}_{m}(\tau, z, v)dv = \Coef_{x^{0}}\mathcal{L}_{m}(\tau, z, v) = L_{m}(\tau, z).
    \]
    To justify the second equality above, note that for fixed $z$ and sufficiently small $|q|$, the $q^{\frac{1}{2}}$-expansions of the theta ratios in the definition of $\mathcal{L}_{m}$ on $|x|=1$ converge uniformly. The theta series in the numerator converges uniformly there and $\vartheta_{3}(\tau, v) = 1 + O(q^{\frac{1}{2}})$ uniformly for $-1 \leq v \leq 0$. Therefore, the reciprocal has a convergent geometric expansion, and termwise integration extracts the formal constant term in $x$. We therefore conclude
    \[
    L_{m}(\tau, z) = \chi_{m}(\tau, z) - \frac{\pi^{2}}{3}E_{2}(\tau) r_{-2}(\tau, z) \in \mathcal{Q}_{m}.
    \]
    \end{proof}

    We are now prepared to give the proof of Theorem \ref{thm: KL Theorem in Main Body}. This immediately proves Theorem \ref{thm:intro KL thm}, and completes the proof of Theorem \ref{thm: Main F_0,1 Theorem Intro}.
    
    \begin{proof}[Proof of Theorem \ref{thm: KL Theorem in Main Body}]

    Recall the weight-zero quasi-Jacobi form $\varphi(\tau, z)$ defined in \eqref{eqn: main QJac in intro}, whose Fourier coefficients we denote by $c(n, \ell)$. Using the Hecke operators $V_{m}$, we define
    \[
    \mathcal{H}(\Omega) = \log P(\tau) + \frac{1}{12} \sum_{m=1}^{\infty}Q^{m} (V_{m}\varphi)(\tau, z).
    \]
    Expressing the Hecke operators in terms of the Fourier coefficients, it is a simple computation to show
    \begin{equation}\label{eqn: H in terms of Fourier coefficients}
    \mathcal{H}(\Omega) = \log P(\tau) + \frac{1}{12} \sum_{\substack{m \geq 1, n \geq 0 \\ \ell \in \ZZ}} \sum_{d=1}^{\infty} \frac{1}{d} c(nm, \ell)Q^{dm} q^{dn} y^{d\ell}.
    \end{equation}
    Since $c(0,\ell) = 12 \delta_{\ell, 0}$, the contribution to $\mathcal{H}$ on the union of the $Q=0$ and $q=0$ loci is $\log P(\tau) + \log P(\rho)$, and the remaining terms with $m,n \geq 1$ are symmetric in $Q$ and $q$. Therefore, $\mathcal{H}$ is symmetric and agrees with $\log \Delta_{\KL}$ restricted to the union of the $Q=0$ and $q=0$ loci.  
    
    We want to show $\log \Delta_{\KL} = \mathcal{H}$. To get a contradiction, assume they are not equal and let $m$ be the minimal positive integer such that
    \[
    D_{m} := L_{m}-\frac{1}{12} V_{m}\varphi \neq 0.
    \]
    We have already established that $L_{m} \in \mathcal{Q}_{m}$ and by Lemma \ref{lemma: Hecke stability lemma}, we have $V_{m}\varphi \in \mathcal{Q}_{m}$. Hence, $D_{m} \in \mathcal{Q}_{m}$. By the symmetry under exchanging $Q$ and $q$, for all $0 \leq n <m$ the coefficient of $q^{n}$ in $D_{m}$ must vanish. But by the vanishing lemma for $\mathcal{Q}_{m}$ (Lemma \ref{lemma: the main vanishing lemma appendix}), this implies $D_{m}=0$. Therefore, $\Delta_{\KL} = \exp(\mathcal{H})$, and this series has the infinite product form claimed in Theorem \ref{thm: KL Theorem in Main Body} by a simple calculation directly from \eqref{eqn: H in terms of Fourier coefficients}. 
\end{proof}

\appendix

\section{Quasi-Jacobi Forms and Hecke Operators}\label{appendix: vanishing theorem}
Let $q=e^{2 \pi i\tau}$ and $y=e^{2 \pi i z}$, with $(\tau, z) \in \HH \times \CC$. A weak Jacobi form \cite{EichlerZagier} of weight $k$ and integral index $m \geq 0$ is a holomorphic function on $\HH \times \CC$ satisfying the two functional equations
\begin{equation}
\begin{split}
& f\!\left(\frac{a\tau+b}{c\tau+d},
         \frac{z}{c\tau+d}\right)
=
(c\tau+d)^k
\exp\!\left(\frac{2\pi i m c z^2}{c\tau+d}\right)
f(\tau,z) \\[10pt]
& f(\tau,z+\lambda\tau+\mu)
=
q^{-m\lambda^{2}}y^{-2 m \lambda}
f(\tau,z)
\end{split}
\end{equation}
for all $\begin{pmatrix}a&b\\c&d\end{pmatrix}
\in \mathrm{SL}_2(\mathbb{Z})$ and $\lambda, \mu \in \ZZ$, and admitting a Fourier expansion of the form
\[
f(\tau, z) = \sum_{n \geq 0, \ell \in \ZZ} c(n,\ell) q^{n} y^{\ell}.
\]
The adjective \emph{weak} means that we allow non-zero Fourier coefficients $c(n,\ell)$ with $4nm-\ell^{2}<0$. Of interest in this paper are the two weak Jacobi forms
\begin{equation}
    \begin{split}
        & \phi_{-2,1}(\tau,z) = -\frac{\vartheta_{1}(\tau,z)^{2}}{\eta(\tau)^{6}} = y^{-1}(1-y)^{2} \prod_{n=1}^{\infty} \frac{(1-yq^{n})^{2}(1-y^{-1}q^{n})^{2}}{(1-q^{n})^{4}} \\[7pt]
        & \phi_{0,1} = 4 \bigg( \frac{\vartheta_{2}(\tau, z)^{2}}{\vartheta_{2}(\tau,0)^{2}} + \frac{\vartheta_{3}(\tau, z)^{2}}{\vartheta_{3}(\tau,0)^{2}} + \frac{\vartheta_{4}(\tau, z)^{2}}{\vartheta_{4}(\tau,0)^{2}} \bigg).
    \end{split}
\end{equation}
defined in terms of the standard Jacobi theta series
\[
\begin{aligned}
\vartheta_1(\tau,z)
&=-i\sum_{n\in\mathbb{Z}}
  (-1)^n q^{\frac12(n+\frac12)^2}y^{n+\frac12}, \qquad \quad \vartheta_3(\tau,z)
=\sum_{n\in\mathbb{Z}}
  q^{\frac12n^2}y^n,\\[7pt]
\vartheta_2(\tau,z)
&=\sum_{n\in\mathbb{Z}}
  q^{\frac12(n+\frac12)^2}y^{n+\frac12}, \qquad \qquad \quad \quad  \,\,\,\,\,  \vartheta_4(\tau,z)
=\sum_{n\in\mathbb{Z}}
  (-1)^n q^{\frac12n^2}y^n.
\end{aligned}
\]

\begin{defn}
    Let $J^{\weak}_{k,m}$ denote the complex vector space of weak Jacobi forms of weight $k$ and index $m$. Using the quasi-modular Eisenstein series of weight two
     \[
    E_{2}(\tau) = 1 - 24 \sum_{n=1}^{\infty} \sum_{d | n} d q^{n},
    \]
    we define the following space of weak quasi-Jacobi forms of weight zero and index $m$
    \[
    \mathcal{Q}_{m} = J^{\weak}_{0,m} \oplus E_{2}(\tau) J^{\weak}_{-2,m}
    \]
\end{defn}

\noindent Note that $\mathcal{Q}_{m}$ is a subspace of the weight-zero, index-$m$ part of the
full algebra of quasi-Jacobi forms; see
\cite[Appendix~B]{OberdieckHilbertSchemes}. Letting $\Im(\tau)$ denote the imaginary part of $\tau$, there is a standard almost-holomorphic completion of $E_{2}$
\[
\widehat{E}_{2}(\tau) = E_{2}(\tau) - \frac{3}{\pi \Im(\tau)}
\]
which satisfies the weight-two modular transformation law. Hence, if $F = F_{0} + E_{2}F_{-2} \in \mathcal{Q}_{m}$, then we can consider the almost-holomorphic completion 
\[
\widehat{F} = F_{0} + \widehat{E}_{2}F_{-2}. 
\]

\subsection{Hecke Operators}

Let $f \in J^{\weak}_{k,1}$. We define the weight-$k$ and index-$m$ Hecke operator acting on $f$ to be
\[
(V_{k, m} f)(\tau,z) = m^{k-1} \sum_{\substack{ ad=m \\ a, d > 0}} d^{-k} \sum_{b=0}^{d-1} f\bigg( \frac{a \tau + b}{d}, az \bigg), \qquad V_{m}:= V_{0,m}.
\]
By \cite[Section 4]{EichlerZagier}, we have $V_{k,m}f \in J^{\weak}_{k,m}$. However, we are interested in applying the Hecke operators to quasi-modular forms in $\mathcal{Q}_{1}$, using the same formula given above. 

\begin{lemma}\label{lemma: Hecke stability lemma}
    For all $m \geq 1$, if $F \in \mathcal{Q}_{1}$, then $V_{m}F \in \mathcal{Q}_{m}$. More specifically, if $F=F_{0} + E_{2}F_{-2}$, then the coefficient of $E_{2}$ after applying $V_{m}$ is $mV_{-2,m}F_{-2}$. 
\end{lemma}

\begin{proof}
    If $\widehat{F}$ is the almost-holomorphic completion of $F$, as above, then notice that 
    \[
    \widehat{F} = F-\frac{3}{\pi \Im(\tau)}F_{-2}.
    \]
    Therefore, we get the following almost-holomorphic completion, which satisfies the transformation laws of a weight-zero index-$m$ quasi-Jacobi form
    \[
    V_{m}\widehat{F} = V_{m}F - \frac{3}{m \pi} \sum_{\substack{ ad = m \\ a, d >0}} \sum_{b=0}^{d-1} \Im\bigg(\frac{a \tau +b}{d}\bigg)^{-1} F_{-2}\bigg( \frac{a \tau +b}{d}, az\bigg).
    \]
    Since $\Im(\frac{a \tau + b}{d})^{-1} = \frac{d}{a} \Im(\tau)^{-1}$, a direct calculation shows that we can write
    \[
    V_{m}\widehat{F} = V_{m} F - \frac{3}{\pi \Im(\tau)} H_{m}, \qquad H_{m}(\tau, z) := m (V_{-2,m} F_{-2})(\tau, z)
    \]
    where $H_{m} \in J^{\weak}_{-2,m}$. It is then straightforward to see that
    \[
    V_{m}F-E_{2}H_{m} = V_{m}\widehat{F}-\widehat{E}_{2}H_{m}.
    \]
    Since the left-hand side is holormorphic, the right-hand side is as well, and both satisfy the weight-zero index-$m$ Jacobi transformation laws. Moreover, the left-hand side is weak because a term originally of the form $q^{n}y^{k}$ only survives the sum over $b$ in $V_{m}F$ if $d|n$, in which case the exponent of $q$ becomes the non-negative integer $\frac{an}{d}$. Hence, $V_{m}F-E_{2}H_{m} \in J^{\weak}_{0,m}$. 
\end{proof}

\subsection{A Vanishing Lemma}

Let $M_{k}$ denote the complex vector space of ordinary modular forms of weight $k$ for $\text{SL}_{2}(\ZZ)$. Let $f(\tau)$ be a non-zero quasi-modular form and consider the Fourier expansion in $q=e^{2 \pi i \tau}$. We define $\ord_{q}(f)$ to be the smallest exponent of $q$ with a non-zero Fourier coefficient. If $f$ has positive even weight $k$ and depth at most one, meaning
\[
f \in M_{k} \oplus E_{2} M_{k-2},
\]
then Pellarin and Nebe \cite[Lemma 2.1, Theorem 2.3]{PellarinNebe} prove
\[
\ord_{q}(f) \leq \left\lfloor \frac{k}{6} \right\rfloor.
\]

For a weak Jacobi form $F$, we will similarly define $\ord_{q}(F)$ to mean the smallest exponent of $q$ with a non-zero coefficient in the $q$-expansion of $F$. 

\begin{lemma}\label{lemma: the main vanishing lemma appendix}
    For all $m \geq 1$, a non-zero quasi-Jacobi form $F \in \mathcal{Q}_{m}$ of weight zero satisfies
    \[
    \ord_{q}(F) \leq \left\lfloor \frac{m}{3} \right\rfloor < m.
    \]
    In particular, if $\ord_{q}(F) \geq m$, then $F=0$.    
\end{lemma}

\begin{proof}
    Let $A = \phi_{-2,1}$ and $B= \phi_{0,1}$. By the definition of $\mathcal{Q}_{m}$, it follows by \cite[Theorem 9.3]{EichlerZagier} that we can write
    \[
    F = \sum_{a=0}^{m} f_{a} A^{a} B^{m-a},
    \]
    where $f_{a} \in M_{2a} \oplus E_{2} M_{2a-2}$ is a quasi-modular form of weight $2a$. We must have at least one non-zero $f_{a}$, so we can write
    \[
    s = \min_{f_{a} \neq 0} \big(\ord_{q}(f_{a}) \big), \qquad f_{a} = c_{a}q^{s} + O(q^{s+1}).
    \]
    Here $c_{a}=0$ if $\ord_{q}f_{a} > s$, and at least one $c_{a}$ is non-zero. Set $t=y+y^{-1}$. From the $q^{0}$-terms in $A$ and $B$ (which are easily seen to be $y^{-1}-2+y$ and $y^{-1} + 10 + y$, respectively) we get
    \[
    \Coef_{q^{s}}F = \sum_{a=0}^{m} c_{a} (t-2)^{a}(t+10)^{m-a} = (t+10)^{m} \sum_{a=0}^{m}c_{a} \bigg(\frac{t-2}{t+10}\bigg)^{a}
    \]
    and we know this cannot vanish identically since $(t-2)/(t+10)$ cannot satisfy any non-zero polynomial constraint over $\CC$. Therefore, if $F$ is non-zero, we must have
    \[
    \ord_{q}(F) = \min_{f_{a} \neq 0} \big(\ord_{q}(f_{a}) \big) \leq \left\lfloor \frac{m}{3} \right\rfloor < m
    \]
    by Pellarin and Nebe's bound discussed above for each non-zero $f_{a}$ of positive weight $2a \leq 2$. For $a=0$, we note that if $f_{0} \neq 0$, then it is constant and has order zero.  
\end{proof}

\bibliographystyle{alphaurl}
\bibliography{references}

\end{document}